\documentclass[11pt,leqno]{amsart}
\usepackage[T1]{fontenc}
\usepackage{lmodern,amsmath,amssymb}
\usepackage[a4paper,textwidth=150mm,
  textheight=674pt,hcentering,top=26mm,headheight=6mm,headsep=5mm]{geometry}
\usepackage[hidelinks,unicode,hypertexnames=false,bookmarksdepth=2]{hyperref}
\usepackage[expansion=false]{microtype}
\numberwithin{equation}{section}
\date{}
\subjclass[2020]{Primary 11A07, 11R45. Secondary 11N13, 11N36, 11R37}
\keywords{Least primitive roots, narrow ideal classes, Kummer extensions,
  Chebotarev density theorem, Selberg sieve, mean values}
\hypersetup{pdftitle={Least primitive roots and narrow ideal classes},
  pdfsubject={Analytic number theory},pdfauthor={Tianze Wang}}
\allowdisplaybreaks[1]
\theoremstyle{plain}
\newtheorem{theorem}{Theorem}[section]
\newtheorem{corollary}[theorem]{Corollary}
\newtheorem{proposition}[theorem]{Proposition}
\newtheorem{lemma}[theorem]{Lemma}

\newcommand{\Q}{\mathbb Q}
\newcommand{\Z}{\mathbb Z}
\newcommand{\R}{\mathbb R}
\newcommand{\N}{\mathrm N}
\newcommand{\OK}{\mathcal O_K}
\newcommand{\p}{\mathfrak p}
\newcommand{\q}{\mathfrak q}
\newcommand{\fr}{\mathfrak r}
\newcommand{\ai}{\mathfrak a}
\newcommand{\bi}{\mathfrak b}
\newcommand{\Cl}{\mathrm{Cl}}
\DeclareMathOperator{\rk}{rk}
\DeclareMathOperator{\Li}{Li}
\DeclareMathOperator{\rad}{rad}
\newcommand{\ee}{\mathrm e}
\newcommand{\dd}{\,\mathrm d}
\newcommand{\PP}{\mathbb P}
\newcommand{\E}{\mathbb E}
\newcommand{\Px}{\mathbb P_x}
\newcommand{\Ex}{\mathbb E_x}
\newcommand{\ind}{\mathbf 1}
\newcommand{\cA}{\mathcal A}
\newcommand{\cB}{\mathcal B}
\newcommand{\cC}{\mathcal C}
\newcommand{\cH}{\mathcal H}
\newcommand{\err}{\mathcal E}
\newcommand{\spc}{\mathrm{sp}}
\DeclareMathOperator{\val}{div}
\newcommand{\htop}{h^+}
\newcommand{\sieveprod}{\vartheta}
\DeclareMathOperator{\lcm}{lcm}
\newcommand{\logx}{\mathcal L}
\newcommand{\muar}{\mu_{\mathrm{ar}}}
\newcommand{\QR}{\mathcal H_{\Q}}

\title[On least primitive roots and narrow ideal classes]{On least primitive roots and narrow ideal classes}

\author{Tianze Wang}
\address{Institute of Mathematics, Henan Academy of Sciences,
  Zhengzhou 450046, China, and School of Mathematics and Statistics,
  North China University of Water Resources and Electric Power,
  Zhengzhou 450046, China}
\email{wtz@ncwu.edu.cn}
\thanks{ }

\begin{document}

\begin{abstract}
Let $g(p)$ and $G(p)$ be the least positive and the least prime
primitive roots modulo a prime $p$. Assuming GRH for Dedekind
zeta functions, we prove that
\[
 \log\frac{\#\{p\le x:G(p)>y\}}{\#\{p\le x:g(p)>y\}}
        \sim\kappa\,\frac{y}{(\log y)^3},\qquad \kappa=0.97069\ldots,
\]
uniformly as $x,y\to\infty$ with $y/\log y\le c_*\log x$ for
sufficiently small $c_*>0$. The logarithms of the corresponding
proportions first differ in the third term. We obtain it by
sieving together the multiples of each large prime. Over a
number field the leading terms for norms of totally positive
primitive roots differ precisely when the narrow class number
exceeds one. We also prove the mean value conjectures of
Elliott and Murata for $p$ and their analogues for $2p$.
\end{abstract}
\maketitle

\section{Introduction}\label{sec:intro}

The least positive quadratic nonresidue of an odd prime $p$
is prime. The least positive primitive root $g(p)$ may be
smaller than the least prime primitive root $G(p)$. For instance,
the orders of $2,3,4,5,6,7$ modulo $41$ are $20,8,10,20,40,40$,
respectively, so $g(41)=6$ and $G(41)=7$.

Write $\Px,\Ex$ for probability and mean over the primes $p\le x$.
We use natural logarithms, write $\log_2 y=\log\log y$ and put
$H=y/(\log y)^3$. Let $\gamma$ denote Euler's constant.
Throughout the paper we assume
\begin{equation}\tag{D}\label{eq:D}
  \zeta_F(s)=0,\quad 0<\Re s<1
  \quad\Longrightarrow\quad \Re s=\tfrac12
  \quad\text{for every number field }F .
\end{equation}
Our arguments do not depend on the proposed proof of
\eqref{eq:D} in \cite{ERH}.

\begin{theorem}\label{th:rational}
Assume \eqref{eq:D}. Let $x,y\to\infty$ subject to
\begin{equation}\label{eq:range}
                  y/\log y\le c_*\log x,
\end{equation}
where $c_*>0$ is a sufficiently small absolute constant.
Uniformly in this range,
\begin{equation}\label{eq:ratio}
 -\log\Px(g>y\mid G>y)
  =\log\frac{\Px(G>y)}{\Px(g>y)}
  =\kappa H+O\left(H\,\frac{(\log_2 y)^2}{\log y}\right).
\end{equation}
Here $\kappa=0.97069\ldots$ is given by \eqref{eq:kappa} or \eqref{eq:kapseries}.
\end{theorem}

For both minima we have
\begin{equation}\label{eq:common}
 -\log\Px(W>y)=\ee^{-\gamma}H\big(\log y+3\log_2 y+O(1)\big)
                          \qquad(W=g,G).
\end{equation}
Yet among primes with $G>y$ the proportion with $g>y$ tends
to zero faster than any negative power of $y$. For each fixed
$\xi>0$ almost all primes with $G>y$ have a composite primitive
root below $\xi y$. The proportion of primes in $(\ee^{-\gamma}H/2,\ee^{-\gamma}H]$
dividing $p-1$ tends in probability to one given $G>y$, and to
zero given $g>y$ (Corollary~\ref{cor:boundary}).

\subsection{The mean values}\label{sec:history}
Erd\H{o}s \cite{Erdos} proved that the mean of the least positive
quadratic nonresidue tends to $\sum_{j\ge1}p_j/2^j$, where $p_j$
is the $j$th prime. For primitive roots, Elliott and Murata
\cite{EM,EM2} conjectured the existence of the finite limits
\begin{equation}\label{eq:averages}
   \lim_{x\to\infty}\frac1{\pi(x)}\sum_{p\le x}g(p),\qquad
   \lim_{x\to\infty}\frac1{\pi(x)}\sum_{p\le x}G(p).
\end{equation}
These are the two questions for prime moduli in Moree
\cite[\S10, Problem~20]{Moree}. Burgess and Elliott \cite{BE}
had obtained the unconditional bound $O((\log x)^2(\log\log x)^4)$
for the first average. In 1991 Murata \cite[Theorem~3]{MurataA}
reported joint work with Elliott proving convergence under GRH
for $g^\delta$ and $G^\delta$ when $0<\delta<1/2$. The case
$\delta=1$ for $g$ was still open under GRH in 2025
\cite[p.~4 of the preprint]{FP}.

The densities for fixed bounds are known under GRH
\cite{EM,PSnum,PSprime}. Since $g\le G$, it suffices to control
large values of $G$. For both means we need only the leading
term of \eqref{eq:common} for $y\le\sqrt{\log x}$
(Proposition~\ref{prop:first}).

Under GRH Murata \cite{Murata,MurataA} proved that for fixed
$D>0$ the proportion of primes $p\le x$ with
$G(p)\ge D\log p\log\log p$ is $O_D(1/\log\log x)$.
For every sufficiently small fixed $b>0$ we obtain
\begin{equation}\label{eq:murata}
 \log\frac{\#\{x/2<p\le x:G(p)\ge b\log p\log\log p\}}
               {\pi(x)-\pi(x/2)}
 =-(b\ee^{-\gamma}+o(1))\frac{\log x}{\log\log x}.
\end{equation}
Apply \eqref{eq:common} on $(x/2,x]$ with
$y=(b\pm\varepsilon)\log x\log\log x$ and let
$\varepsilon\rightarrow0^+$.

\subsection{The narrow class group}
Let $K$ be a number field of degree $n$, with ring of integers
$\OK$. Write $\N$ for the absolute ideal norm and put
$\N\alpha=\N((\alpha))$ for $\alpha\ne0$. For a prime ideal $\p$
put $q=\N\p$ and $A_\p=(\OK/\p)^\times$. Among the totally
positive elements of $\OK$ whose residues generate $A_\p$,
let $g_K(\p)$ be the least norm and $G_K(\p)$ the least norm
which is a rational prime. Total positivity means positivity
at every real place.

For existence take a totally positive lift $\alpha$ of a
generator, adding a multiple of the residue characteristic
if necessary. By the prime ideal theorem the narrow ray class
of $(\alpha)$ modulo $\p$ contains primes of degree one, since
those of higher degree contribute only $O_K(\sqrt X)$ up to
norm $X$. Such a prime has a totally positive generator congruent
to $\alpha$ modulo $\p$. Over $\Q$ we recover $g,G$, with
$g(2)=1$ and $G(2)=3$.

Write $\cC=\Cl^+(K)$ and $\htop=|\cC|$. We again use $\Px,\Ex$,
now choosing $\p$ uniformly among the prime ideals with norm in
$\mathcal I(x)=(0,x]$ or $(x/2,x]$. Write $\pi_K(x)$ for the
number in the first interval. Unless otherwise stated,
$x,y\to\infty$ subject to \eqref{eq:range}, with $c_*$ sufficiently
small in terms of $K$.

\begin{theorem}\label{th:separation}
Assume \eqref{eq:D} and fix $0<\xi\le1$. Uniformly in
\eqref{eq:range},
\begin{equation}\label{eq:separation}
 -\log\Px(g_K>\xi y\mid G_K>y)
 \sim \kappa_K(\xi)\frac{y}{(\log y)^{\alpha_K}},\qquad
 \alpha_K=
 \begin{cases}
 3,&\htop=1,\\
 2,&\htop>1 .
 \end{cases}
\end{equation}
Here $\kappa_K(\xi)>0$. If $\htop>1$, then $\kappa_K(\xi)$ is
linear in $\xi$. If $\htop=1$ and $Q_1$ is the least norm of a
prime ideal of $K$, then, as $\xi\rightarrow0^+$,
\[
 \kappa_K(\xi)\sim\frac{\ee^{-\gamma}}{Q_1}\,\xi\log(1/\xi).
\]
\end{theorem}

Let $a_C$ be the least norm of an integral ideal in the inverse
of the narrow class $C$. A prime ideal $\q\in C$ divides a
narrowly principal ideal of norm at most $y$ precisely when
$\N\q\le y/a_C$, since its cofactor must lie in $C^{-1}$.
For prime norm we must have cofactor $\OK$ and degree one. Put
\begin{equation}\label{eq:marg}
 B_K=\sum_{C\ne1}\frac1{a_C},\qquad
 \lambda_G=\frac{\ee^{-\gamma}}{\htop},\qquad
 \lambda_g=\lambda_G(1+B_K).
\end{equation}
Theorem~\ref{th:tail} gives
\[
 -\log\Px(g_K>y)\sim\lambda_g\,\frac{y}{(\log y)^2},\qquad
 -\log\Px(G_K>y)\sim\lambda_G\,\frac{y}{(\log y)^2}.
\]
Hence $\kappa_K(\xi)=\lambda_G B_K\xi$ if $\htop>1$.
For example $\Q(\sqrt3)$ has class number one by the Minkowski
bound, but no unit of norm $-1$, by reduction modulo $3$.
Thus $\htop=2$. The conjugates of $1+\sqrt3$ have opposite
signs, so $(1+\sqrt3)$ represents the nontrivial narrow class.
Its norm $2$ is minimal, giving $\kappa_K(\xi)=\ee^{-\gamma}\xi/4$.

When $\htop=1$ the same large prime ideals occur in both counts.
The difference comes from their multiples. For $\xi$ tending
to zero see Corollary~\ref{cor:shrinking}.

\subsection{The limiting distribution and the means}
Put $\nu_x(i,j)=\Px(g_K=i,G_K=j)$, $\logx=\log x$,
$\logx_2=\log\log x$ and $\logx_3=\log\log\log x$.

\begin{theorem}\label{th:mom}
Assume \eqref{eq:D}. The pair $(g_K,G_K)$ has a limiting
distribution $\nu$ on integer pairs $1\le i\le j$. For every
fixed $b\ge0$,
\begin{equation}\label{eq:variation}
 \sum_{1\le i\le j} j^b |\nu_x(i,j)-\nu(i,j)|
 \ll_{K,b}\frac{\logx_2^{\,b+1}\logx_3^{\,2b}}{\logx}.
\end{equation}
In particular, for all fixed $s,t\ge0$,
\[
 \lim_{x\to\infty}\Ex[g_K^sG_K^t]
       =\sum_{1\le i\le j}i^sj^t\nu(i,j)<\infty .
\]
The expansion \eqref{eq:tail} holds for $\nu$ as $y\to\infty$.
For $K=\Q$, \eqref{eq:variation} also holds for the joint law of
$(g,G,p\bmod8)$, with the sum extended over the residue classes.
\end{theorem}

The two means in \eqref{eq:averages} are given by \eqref{eq:EM}
with error $O(\logx_2^2\logx_3^2/\logx)$. The first is strictly
smaller, since $g\le G$ and the limiting proportions for $g>y$
and $G>y$ differ for all large $y$ by \eqref{eq:ratio}.

Reduction modulo an odd prime $p$ identifies $(\Z/2p\Z)^\times$
with $(\Z/p\Z)^\times$. Thus $g(2p),G(2p)$ are the corresponding
minima among odd integers. Both increase strictly if $2$ is
primitive modulo $p$, which holds on a set of positive density
\cite{Hooley}. Hence both means increase (Corollary~\ref{cor:odd}).
In the range \eqref{eq:range},
\begin{equation}\label{eq:oddintro}
 -\log\Px\big(g(p)>y\mid g(2p)>y\big)
           \sim \frac{2\ee^{-\gamma}}3 h_2(1/4)\frac{y}{(\log y)^3},
\end{equation}
where $h_2(t)=-t\log t-(1-t)\log(1-t)$. For the effect of
replacing $g(p)>y$ by $g(p)>\eta y$ as $\eta\to0$ see
Proposition~\ref{prop:insert}.

\subsection{The size of \texorpdfstring{$g$}{g} when \texorpdfstring{$G>y$}{G exceeds y}}
Write $n_2(p)$ for the least positive quadratic nonresidue.
Under a Riemann hypothesis for Kummer extensions, Schinzel
\cite[Corollary~1]{Schinzel} determined the joint density for
prescribed values of $n_2(p)$ and $G(p)$ with $n_2(p)>2$.
Given $G>y$, we have $g/y\to0$ in probability. The order of $g$
depends on $p\bmod8$. Indeed, for an odd prime $q\mid p-1$
the symbol $(q/p)$ is determined by $p\bmod4$, whereas $(2/p)$
depends on $p\bmod8$.

Put $k=\pi(y)-1$, write $b=p\bmod8$, and for $y$ sufficiently
large define $z>\ee$ and $R$ by
\begin{equation}\label{eq:zyn}
 z\log z\,(\log z-\ee^{-\gamma})=\ee^{-\gamma}k,\qquad R=\log z .
\end{equation}
Thus $z\sim \ee^{-\gamma}H$ and $R\sim \log y$.

\begin{theorem}\label{th:twolaws}
Assume \eqref{eq:D}. Let $x,y\to\infty$ with
\begin{equation}\label{eq:shortx}
        \limsup\frac{\ee^{-\gamma}y}{(\log y)^2\log\log x}<1 .
\end{equation}
All estimates below are uniform if the quotient in
\eqref{eq:shortx} is at most $1-\varepsilon$ for a fixed
$\varepsilon>0$, with the arguments of distribution functions fixed.
Conditional on $G>y$, the probabilities of $b=1$ and $b=5$ are, respectively,
\[
 \frac12+\frac{\ee^{-\gamma}}{2R}+O(R^{-2}),\qquad
 \frac12-\frac{\ee^{-\gamma}}{2R}+O(R^{-2}).
\]
For each $t\ge0$,
\begin{equation}\label{eq:smallg}
   \Px(g>tR\mid G>y,\ b=5)\longrightarrow \exp(-2\ee^{-\gamma}t/3).
\end{equation}
For each $t\in\R$,
\begin{equation}\label{eq:bigg}
 \Px\left(\frac{2zR}{g}-2R+3\log R+\log 8+\gamma<t
               \ \middle|\ G>y,\ b=1\right)
                 \longrightarrow\exp(-\ee^{-t}).
\end{equation}
Every median $m_y$ of $g$ given $G>y$ satisfies
\begin{equation}\label{eq:median}
        \frac{2zR}{m_y}=2R-2\log R-\log8+\frac{3\log R}{R}
                                                  +O(R^{-1}).
\end{equation}
The same conclusions hold if $x\to\infty$ first and then $y\to\infty$.
\end{theorem}

For almost all $p$ with $G>y$, every odd prime up to $2z/5$
divides $p-1$. In this range the nonresidues for $b=5$ are
then precisely the integers of odd $2$-adic valuation. For
$b=1$ there are none, and any composite primitive root below
$6z/5$ is twice an odd prime not dividing $p-1$. Write $P_-(p)$
for the least odd prime not dividing $p-1$.
For $b=1$ the reciprocals of $P_-(p)$ and $g(p)$, suitably
normalised, have independent Gumbel limits (Corollary~\ref{cor:gap}).

Given $G>y$, the limiting distribution of $g/z$ gives equal
weight to $0$ and $1$. Every point of $[0,1]$ is a median of
this distribution, yet $m_y/z\to1$. The excess $\ee^{-\gamma}/(2R)+O(R^{-2})$
in the proportion of primes in the class $1\bmod8$ decides
the matter.

\subsection{The source of the third term}\label{sec:method}
Let $E^+$ be the group of totally positive units, $r=\rk E^+$
and $d=1+r$. If every unit in $E^+$ is an $\ell$th power
modulo $\p$, the $\ell$th power condition is the same for all
totally positive generators of an ideal prime to $\p$.

For each prime $\ell\le u$ impose $q\equiv1\bmod\ell$ and the
$r$ unit conditions. Their contribution to the negative logarithm
of the density should be about $du$. Of the narrowly principal
ideals of prime norm up to $y$, Mertens' theorem suggests that
about $\lambda_G y/(\log y\log u)$ remain. Treating these ideals
as independent leads us to minimise $du+\lambda_G y/(\log y\log u)$.
Thus $u\sim(\lambda_G/d)H$ and $\log u=\log y-3\log_2 y+O(1)$.

Over $\Q$ suppose $p>y$ and $\ell\mid p-1$. A prime $s$ in
$(y/3,y/2]$ has only the multiples $s,2s$ up to $y$. If $s$
is an $\ell$th power modulo $p$, so is $2s$ precisely when $2$
is. One condition on $2$ therefore serves for all such $s$.
In general, if $p_j$ is the least $\ell$th power nonresidue,
all multiples up to $y$ of an $\ell$th power $s\le y$ are powers
precisely when $s/y>1/p_j$. For odd $\ell$ the density for this
choice of $p_j$, including $\ell\mid p-1$, is $\ell^{-j}$
(Lemma~\ref{lem:prices}).

Put $t_+=\max(t,0)$ and, for $v>0$,
\[
 \Psi_G(v)=(\ee^{-\gamma}/v-1)_+,\qquad
 \Psi_g(v)=\max_{j\ge1}\left(\frac{\ee^{-\gamma}(1-1/p_j)}{v}-j\right)_+ .
\]
For $\ell=vH$ the interval $s/y>1/p_j$ contributes
$\ee^{-\gamma}(1-1/p_j)\log y/v$ to the logarithm to first order. The factor
$\ell^{-j}$ subtracts $j\log\ell\sim j\log y$. Taking the largest
difference and summing over $\ell$ gives
\begin{equation}\label{eq:kappa}
     \kappa=\int_0^\infty\big(\Psi_G(v)-\Psi_g(v)\big)\dd v.
\end{equation}
The integrand is integrable at zero by Lemma~\ref{lem:entropy},
though neither term is. Only $\Psi_G$ is positive on $(\ee^{-\gamma}/2,\ee^{-\gamma})$.

Over $K$ the admissible cofactors in each narrow class form an
initial segment when ordered by norm. The number of independent
conditions is given by the rank of the divisors of their ratios,
taken over all classes together. By \eqref{eq:rankminimum} each
maximum reduces to a finite calculation. Only the least concave
majorant of these maxima enters the integral.

Following Hooley \cite{Hooley} and Matthews \cite{Matthews}, we
express the power residue conditions by complete splitting in
Kummer extensions. For uniform estimates with one base see Fan
and Pollack \cite{FP}. For $m$ bases, Pappalardi
\cite[Theorem~4.13]{Pappalardi} counts, under GRH, the primes
$p\le x$ for which at least one of the first $m$ odd primes is
a primitive root. The error bound there is
$O(C^m x\log\log x/(\log x)^2)$ for some absolute $C>1$.
At the upper end of \eqref{eq:range} we have
$m=\pi(y)-1\asymp\log x$, and the bound exceeds $\pi(x)$.

We fix the representatives in disjoint cases. Selberg's square
and its linear multiple estimate the intersections with a
relative error which sums without loss. To exclude all the
representatives we truncate inclusion--exclusion at an order
comparable with the mean number left by the sieve
(Proposition~\ref{prop:square} and Lemma~\ref{lem:outer}).
Compare Ford and Halberstam \cite{FH} on grouping prime
exponents. The absolute errors acquire a factor
$\exp(O(y/\log y))$ for each fixed set of conditions. This
accounts for the small constant in \eqref{eq:range}.

Section~\ref{sec:joint} deduces Theorems~\ref{th:rational}
and~\ref{th:separation} from Theorem~\ref{th:tail}, proved in
Sections~\ref{sec:sieve} and~\ref{sec:bounds}. For the means
in \eqref{eq:averages} Sections~\ref{sec:arithmetic}
and~\ref{sec:limits} suffice.


\section{The joint distribution and the third term}\label{sec:joint}

For $0\le\xi\le1$ put $\cA_\xi=\{g_K>\xi y,\ G_K>y\}$. Then
\begin{equation}\label{eq:subtract}
 -\log\Px(g_K>\xi y\mid G_K>y)
       =\log\Px(\cA_0)-\log\Px(\cA_\xi).
\end{equation}
We use the notation
\begin{equation}\label{eq:scales}
 Y=\frac{y}{(\log y)^2},\qquad H=\frac{y}{(\log y)^3},\qquad
 \err=H\,\frac{(\log_2 y)^2}{\log y}.
\end{equation}
We take $0\log0=0$. Implied constants may depend on $K$ and
on parameters declared fixed.

\subsection{The possible cofactors}
Call a nonzero integral ideal \emph{relevant} if it is narrowly
principal and its norm is either at most $\xi y$ or a prime at
most $y$. Thus $\cA_\xi$ says that no totally positive generator of a
relevant ideal is primitive modulo $\p$.

In each inverse class $C^{-1}$ fix an integral ideal $\ai_C$
of least norm $a_C$, with $\ai_1=\OK$. A prime ideal of degree
one in $C$ can divide a relevant ideal only up to norm $b_Cy$, where
\begin{equation}\label{eq:classcoeff}
 \begin{aligned}
 b_1&=1, & b_C&=\xi/a_C\quad(C\ne1),\\
 c&=\frac{\ee^{-\gamma}}{\htop}\sum_C b_C, &
 c_1&=\frac{\ee^{-\gamma}}{\htop}\sum_C b_C(1-\log b_C).
 \end{aligned}
\end{equation}
Let $\q$ be a degree-one prime ideal in $C$ and write $\N\q=ty$.
The relevant multiples of $\q$ are the $\q\bi$ with cofactor $\bi$ in
\begin{equation}\label{eq:cof}
 \cB_C(t)=\{\ai_C\}\cup
   \{\bi\ \text{integral}: [\bi]=C^{-1},\ t\N\bi\le\xi\}
     \qquad(0<t\le b_C).
\end{equation}
For $t>b_C$ set $\cB_C(t)=\varnothing$. If $C\ne1$, the second
set in \eqref{eq:cof} already contains $\ai_C$. If $C=1$, the
first set includes the cofactor $1$ even when $t>\xi$.

The ratio of two cofactors in the same class is narrowly
principal. Once we have imposed the conditions on the units, we
can count the independent conditions on these ratios by taking
valuations. Write $\val\bi=\sum_{\fr}v_{\fr}(\bi)e_{\fr}$, where
$\fr$ runs over the prime ideals of $K$. For a finite dimensional
subspace $V$ of $\bigoplus_{\fr}\Q e_{\fr}$ put
\begin{equation}\label{eq:finitefield}
 m_C(V)=\min_{\substack{\bi\ \text{integral},\ [\bi]=C^{-1}\\
          \val\bi-\val\ai_C\notin V}}\N\bi,\qquad
 M(V)=c-\frac{\ee^{-\gamma}\xi}{\htop}\sum_C\frac1{m_C(V)} .
\end{equation}
To see that the minimum exists, multiply $\ai_C$ by a narrowly
principal prime ideal outside the support of $V$. The choice
of $\ai_C$ is immaterial. Either all the ideals of least norm
in $C^{-1}$ have the same divisor modulo $V$, or every choice
gives $m_C(V)=a_C$.

For $0<t\le b_C$ the differences $\val\bi-\val\ai_C$ with
$\bi\in\cB_C(t)$ all belong to $V$ if and only if $t>\xi/m_C(V)$.
Thus the first cofactor missed by $V$ determines the whole
interval. Writing $A_{C,V}(t)=\ind_{\xi/m_C(V)<t\le b_C}$, we have
\[
 M(V)=\frac{\ee^{-\gamma}}{\htop}\sum_C\int_0^1 A_{C,V}(t)\dd t,
\]
since $m_C(V)\ge a_C$ and $m_1(V)>1$. These intervals give the
prime ideal count in \eqref{eq:pnt}. The congruence on $q$
and the conditions on the units together require $d=1+r$
conditions. Of $j$ conditions in all, at most $j-d$ are then
available for the ratios. Accordingly put
\begin{equation}\label{eq:Mj}
 C_j=0\quad(0\le j<d),\qquad
 C_j=\sup_{\dim V\le j-d} M(V)\quad(j\ge d).
\end{equation}
Only the least concave majorant $\widehat C$ of these points
will occur in the answer. To construct it, start at $m=0$.
Choose the last $n>m$ for which $(C_n-C_m)/(n-m)$ is greatest,
join $(m,C_m)$ to $(n,C_n)$, and repeat from $n$. If $C_m=c$,
continue horizontally. Lemma~\ref{lem:entropy} justifies this
construction. Write $\tau_j$ for the successive slopes, repeated
according to the lengths of the intervals, and put
\begin{equation}\label{eq:entropy}
 \tau_j=\widehat C(j)-\widehat C(j-1),\qquad
 \cH=-\sum_{j\ge1}(\tau_j/c)\log(\tau_j/c).
\end{equation}

\begin{theorem}\label{th:tail}
Assume \eqref{eq:D}. As $x,y\to\infty$ in \eqref{eq:range}, uniformly for $0\le\xi\le1$,
\begin{equation}\label{eq:tail}
 -\log\Px(\cA_\xi) =
 cY+H\left[3c\log_2 y+c_1+\frac{c\ee^{-\gamma}}2
               +c(1-\log c+\cH)\right]+O(\err).
\end{equation}
Both $c_*$ and the implied constant depend only on $K$.
The series in \eqref{eq:entropy} converges, with $\cH=\log d$
for $\xi=0$ and $\cH>\log d$ for $\xi>0$.
\end{theorem}

When $\htop=1$, $c=c_1=\ee^{-\gamma}$ and only $\ee^{-\gamma}H\cH$ depends on $\xi$
apart from the error. We evaluate $\cH$ before proving
\eqref{eq:tail}.

\subsection{An integral in terms of the slopes}
The contribution of a prime $\ell=sH$ depends on the function
\begin{equation}\label{eq:psi}
 \Psi(s)=\max_{j\ge0}(C_j/s-j)
 =\max\left(0,\ \sup_V\{M(V)/s-d-\dim V\}\right),\qquad s>0 .
\end{equation}
Here $d$ counts the cyclotomic condition and the $r$ unit
conditions. Each independent divisor of a cofactor ratio
requires one further condition.

\begin{lemma}\label{lem:entropy}
The slopes $\tau_j$ are nonnegative and nonincreasing, with
$\sum_j\tau_j=c$ and $\tau_j\ll_K j^{-2}$. The series in
\eqref{eq:entropy} converges. For $T>c$ and $0<\epsilon<1$,
\begin{equation}\label{eq:entropyid}
 \begin{aligned}
 \Psi(s)&=\sum_{j\ge1}(\tau_j/s-1)_+,\\
 -c\log\epsilon-\int_\epsilon^T\Psi(s)\dd s
       &=c(1-\log c+\cH)+O_K(\sqrt\epsilon)
 \end{aligned}
\end{equation}
as $\epsilon\rightarrow0^+$, uniformly in $\xi$. Moreover
$\cH=\log d$ for $\xi=0$ and $\cH>\log d$ for $\xi>0$.
\end{lemma}
\begin{proof}
For $R\ge\max_C a_C$ let $V$ be spanned by the $e_\fr$
with $\N\fr\le R$. Then $\dim V\ll_K R$ and $m_C(V)>R$ for
every $C$. For $j$ large take $R$ to be a sufficiently small
multiple of $j$, so that $\dim V\le j-d$. Consequently
\[
   0\le c-C_j\le c-M(V)\le \ee^{-\gamma}\xi/R\ll_K 1/j.
\]
Also $\lambda_G\le c\le \ee^{-\gamma}$. If $C_m<c$ the averages
$(C_n-C_m)/(n-m)$ tend to zero and some are positive. There
is therefore a last maximiser $n$. The line through $(m,C_m)$
and $(n,C_n)$ lies above every later point. Its slope is thus
at least that of the next chord. The resulting polygon is
concave and majorises the given points. Every concave majorant
lies above its chords, proving minimality.

Since $C_j\to c$, we have $\sum_j\tau_j=c$. By monotonicity,
$(j/2)\tau_j\le c-C_{\lfloor j/2\rfloor}\ll_K j^{-1}$ for
$j\ge2$, proving the asserted decay and convergence.

For fixed $s>0$, the sum of the positive terms $\tau_j/s-1$
is the largest partial sum, including the empty sum. It is attained
at an endpoint, where $\widehat C(j)=C_j$. This proves the first
identity in \eqref{eq:entropyid}.

Since both integrals diverge at zero, we subtract before
integrating. For $0<s\le T$,
\begin{equation}\label{eq:integratedslopes}
  \frac{c}{s}-\Psi(s)=\sum_j\min(1,\tau_j/s)\ll_K s^{-1/2}.
\end{equation}
For the bound, split the sum at $\lfloor s^{-1/2}\rfloor$ and
use $\tau_j\ll_K j^{-2}$. All terms are nonnegative. Integration
over $(0,T)$ thus gives
\[
  \sum_{\tau_j>0}\tau_j(1+\log(T/\tau_j))
           =c(1+\log(T/c)+\cH).
\]
Omission of $(0,\epsilon)$ costs $O_K(\sqrt\epsilon)$ by
\eqref{eq:integratedslopes}. This proves \eqref{eq:entropyid}.

For $\xi=0$ we have $C_d=c$. The first $d$ slopes equal $c/d$
and all others vanish. For $\xi>0$ fix $j+1$ distinct narrowly
principal prime ideals. For all sufficiently small $t>0$ they
belong to $\cB_1(t)$, and their divisors are independent.
No $V$ of dimension at most $j$ contains all these divisors.
The same interval of $t$ is therefore excluded for every such
$V$, whence $C_j<c$. It follows that
$\tau_1=\max_{j\ge d}C_j/j<c/d$ and
$\cH\ge\log(c/\tau_1)>\log d$.
\end{proof}

\emph{Comparison of two sequences.}
The calculation used only monotonicity, $C_0=0$ and
$0\le c-C_j\ll1/j$ with $c>0$. For two such sequences with the
same limit we obtain the absolutely convergent integral
\[
 \int_0^\infty(\Psi_1(s)-\Psi_2(s))\dd s=c(\cH_2-\cH_1).
\]
If the first sequence dominates the second, the integral is
nonnegative. Equality gives $\Psi_1=\Psi_2$ by continuity and
is equivalent to equality of the majorants. Indeed
$\widehat C(j)=\inf_{s>0}s(j+\Psi(s))$ by
\eqref{eq:entropyid}. For $j>0$ use $s=\tau_j$ when positive
and take $s\downarrow0$ otherwise. For $j=0$ use $s\ge\tau_1$.

\subsection{Dependence on \texorpdfstring{$\xi$}{the second bound}}
We now write $c(\xi),c_1(\xi),\cH_K(\xi)$ for $c,c_1,\cH$. Put
\[
 \Delta_j=\inf_{\dim V\le j}\sum_C\frac1{m_C(V)}
      \quad(j\ge0),\qquad p_\xi=\frac{\xi\Delta_0}{1+B_K\xi}.
\]
When $\htop=1$, order the norms of the prime ideals as
$Q_1\le Q_2\le\cdots$, counting distinct ideals separately.

The infimum defining $\Delta_j$ is a minimum over finitely many
choices. Fix $j+1$ distinct narrowly principal prime ideals
and let $R_j$ be their largest norm. For each $C$ let
$\mathcal T_C$ consist of the norms $\le a_CR_j$ of integral
ideals in $C^{-1}$, and put
\[
 V_C(t)=\operatorname{span}_{\Q}
 \{\val\bi-\val\ai_C:\bi\text{ integral},\
                       [\bi]=C^{-1},\ \N\bi<t\}.
\]
Then
\begin{equation}\label{eq:rankminimum}
 \Delta_j=\min\left\{\sum_C t_C^{-1}:
    t_C\in\mathcal T_C,\
    \dim\left(\sum_C V_C(t_C)\right)\le j\right\}.
\end{equation}
For any $V$ of dimension at most $j$, at least one of the
$j+1$ prime divisors lies outside $V$. Multiplication of each
$\ai_C$ by that prime ideal gives $m_C(V)\le a_CR_j$. Taking
$t_C=m_C(V)$ makes $V_C(t_C)\subseteq V$, so the tuple is
admissible. Conversely, for any admissible tuple the space
$V=\sum_C V_C(t_C)$ satisfies $m_C(V)\ge t_C$ for every $C$.
This proves \eqref{eq:rankminimum} and shows that the supremum
in \eqref{eq:Mj} is attained. The strict inequality in $V_C(t)$
keeps ideals of equal norm together.

\begin{lemma}\label{lem:classone}
For every $K$ we have
\begin{equation}\label{eq:classonepoints}
 \frac{C_{d+j}}{c(\xi)}=1-p_\xi\frac{\Delta_j}{\Delta_0}
                         \qquad(j\ge0).
\end{equation}
If $\htop=1$, then $\Delta_j=1/Q_{j+1}$. For arbitrary $K$ let
$u_j$ be the weights obtained by applying the averaging rule
before \eqref{eq:entropy} to the sequence $(1-\Delta_j/\Delta_0)_{j\ge0}$
of limit one. Put $\mathcal S_K=-\sum_{j\ge1}u_j\log u_j$.
Whenever $p_\xi\le1/(d+1)$,
\begin{equation}\label{eq:smallxi}
 \cH_K(\xi)=h_2(p_\xi)+(1-p_\xi)\log d+p_\xi\mathcal S_K,
\end{equation}
with $h_2$ as in the introduction.
\end{lemma}
\begin{proof}
We have $c(\xi)=\lambda_G(1+B_K\xi)$, so
\eqref{eq:finitefield} and \eqref{eq:Mj} give
\eqref{eq:classonepoints}. Moreover $0<\Delta_0\le 1+B_K$ and
$\Delta_j\ll_K 1/(j+1)$ by taking $V$ generated by the prime
divisors of norm at most $R$, as in Lemma~\ref{lem:entropy}.
The same argument gives $u_j\ll_K j^{-2}$ and convergence of the
series for $\mathcal S_K$.

If $\htop=1$, then $\ai_1=\OK$. Every ideal of norm less than
$Q_{j+1}$ factors over the first $j$ prime ideals. Their coordinate space gives
$m_1(V)\ge Q_{j+1}$. Conversely a space of dimension $j$
misses at least one of the first $j+1$ prime divisors.
Thus $\Delta_j=1/Q_{j+1}$, even when several prime ideals have
the same norm.

Join $(0,0)$ to $(d,1-p_\xi)$ and continue with slopes
$p_\xi u_1,p_\xi u_2,\ldots$. By \eqref{eq:classonepoints} this
is the least concave majorant on each part. It is concave
at the join since $p_\xi u_1\le p_\xi\le(1-p_\xi)/d$. The first
$d$ normalised slopes are therefore $(1-p_\xi)/d$, and the
remaining slopes are $p_\xi u_j$ for $j\ge1$. Substitution in
\eqref{eq:entropy} gives \eqref{eq:smallxi}.
\end{proof}

\subsection{Variation of the third coefficient}\label{sec:pooling}
As $\xi$ varies from zero to one, only a bounded number of the
initial slopes need be combined.

\begin{proposition}\label{prop:pooling}
Let $n$ be the last index at which the sequence
\[
   v_m=\frac{1-p_\xi\sum_{j>m}u_j}{d+m},\qquad m\ge0,
\]
attains its maximum. Then $d+n\le 2d\htop$, and the normalised slopes in
\eqref{eq:entropy} are
\begin{equation}\label{eq:pooling}
 \underbrace{v_n,\ldots,v_n}_{d+n},\quad
                       p_\xi u_{n+1},\ p_\xi u_{n+2},\ldots .
\end{equation}
In particular the coefficient of $H$ in \eqref{eq:tail} after
removal of $3c\log_2 y$, namely
\[
             F_K(\xi)=c_1+c\ee^{-\gamma}/2+c(1-\log c+\cH_K(\xi)),
\]
is strictly concave on $[0,1]$, continuously differentiable on
$(0,1)$ and real analytic there apart from finitely many points.
\end{proposition}
\begin{proof}
By \eqref{eq:classonepoints} the normalised ordinate at $d+j$
is $1-p_\xi\Delta_j/\Delta_0$. Replace the points from $d$
onwards by their least concave majorant on this half-line.
This leaves the overall majorant unchanged. The new ordinate
at $d+j$ is $1-p_\xi\sum_{i>j}u_i$. Hence the steepest chord
from the origin ends at $d+n$. The subsequent slopes are
nonincreasing and $p_\xi u_{n+1}\le v_n$ by maximality. This
proves \eqref{eq:pooling}, including the case of a tie.
Since $m_1(0)\ge2$, we have $\Delta_0\le B_K+1/2$ and hence
$1-p_\xi\ge1/(2\htop)$. Now compare $v_n\le1/(d+n)$ with
$v_0=(1-p_\xi)/d$.

For the last assertion use
\[
     F_K=c_1+c\ee^{-\gamma}/2+c-\sum_j\tau_j\log\tau_j .
\]
The functions $cv_j$ are affine in $\xi$, with distinct
intercepts. The bound on $n$ therefore allows only finitely
many changes of maximiser. Between changes the first $d+n$
slopes equal $cv_n$, and $\tau_{d+j}=\lambda_G\Delta_0\xi u_j$
for $j>n$. The tail can be summed using $\sum u_j=1$ and
$\mathcal S_K<\infty$. At a change the slopes which merge have
a common value, and their sum is the same affine function on
either side. Their contributions to the first derivative thus
agree. Between changes
\[
       F_K''(\xi)=-\frac{\lambda_G B_K}{\xi}
                       -\sum_{\tau_j>0}\frac{(\tau'_j)^2}{\tau_j}<0 .
\]
Indeed $\Delta_j>0$ for every finite $j$ by the independent
principal primes used in Lemma~\ref{lem:entropy}, so a nonzero
tail always remains. Continuity at zero follows from
\eqref{eq:smallxi}. This proves strict concavity.
\end{proof}

\begin{proof}[Proof of Theorem~\ref{th:separation}]
Write $P_\xi=\Px(g_K>\xi y\mid G_K>y)$. Subtract \eqref{eq:tail}
at $0$ from the same formula at $\xi$. Since
\[
 c_1(\xi)=c(\xi)+\lambda_G\xi
                  \sum_{C\ne1}\frac{\log(a_C/\xi)}{a_C},
\]
the leading term of $-\log P_\xi$ is $\lambda_G B_K\xi Y$ if $\htop>1$.
For $\htop=1$ both $c$ and $c_1$ equal $\ee^{-\gamma}$ for every $\xi$, and so
\begin{equation}\label{eq:condone}
 -\log P_\xi=\ee^{-\gamma}\big(\cH_K(\xi)-\log d\big)H+O_K(\err).
\end{equation}
Thus $\kappa_K(\xi)=\ee^{-\gamma}(\cH_K(\xi)-\log d)$ in this case,
positive for $\xi>0$ by Lemma~\ref{lem:entropy}. For every $K$,
\eqref{eq:smallxi} gives
$\cH_K(\xi)-\log d=\Delta_0\xi\log(1/\xi)+O_K(\xi)$ as $\xi\to0^+$.
Since $\Delta_0=1/Q_1$ for $\htop=1$, this proves the theorem.

Keeping the terms in $\xi\log(1/\xi)$ in both cases, we obtain
\begin{equation}\label{eq:condlower}
 \begin{aligned}
 -\log P_\xi={}&\lambda_G B_K\xi(Y+3H\log_2 y)\\
       &+\lambda_G(B_K+\Delta_0)H\xi\log(1/\xi)
           +O_K(H\xi+\err).
 \end{aligned}
\end{equation}
To justify the uniform remainder, use \eqref{eq:smallxi} on a
fixed neighbourhood of zero, where
$h_2(p_\xi)=\Delta_0\xi\log(1/\xi)+O_K(\xi)$.
On the remaining interval $\xi$ is bounded away from zero and
$\cH_K(\xi)\ll_K1$ by Lemma~\ref{lem:entropy}. At zero the
expression $\xi\log(1/\xi)$ is understood by continuity.
\end{proof}

\begin{corollary}\label{cor:shrinking}
Assume \eqref{eq:D} and \eqref{eq:range}. Put
\[
 r_K(y)=\begin{cases}
 \log_2 y/\log y,&\htop=1,\\
 (\log_2 y/\log y)^2,&\htop>1.
 \end{cases}
\]
Then \eqref{eq:separation} holds whenever $0<\xi\le1$ and
$\xi/r_K(y)\to\infty$. There exist $A,c'>0$ depending only on $K$
such that
\begin{equation}\label{eq:conditionalshort}
 \Px(g_K>A y\,r_K(y)\mid G_K>y)\le \exp(-c'\err).
\end{equation}
\end{corollary}
\begin{proof}
For $\htop>1$ use \eqref{eq:condlower}, observing that
$Yr_K(y)=\err$ and $\log(1/\xi)=O(\log_2 y)$ for $\xi\ge r_K(y)$.
For $\htop=1$ the function $\kappa_K(\xi)$ is nondecreasing,
being the pointwise limit of
$-H^{-1}\log\Px(g_K>\xi y\mid G_K>y)$.
For every fixed $A>0$,
$H\kappa_K(A r_K(y))\sim(\ee^{-\gamma}A/Q_1)\err$.
If $\xi/r_K(y)\to\infty$, monotonicity and the arbitrariness of
$A$ give $H\kappa_K(\xi)/\err\to\infty$. In either case a
sufficiently large fixed $A$ gives \eqref{eq:conditionalshort}.
\end{proof}

\subsection{The rational case}\label{sec:rational}
For $K=\Q$ we have $d=1$ and $Q_j=p_j$. Lemma~\ref{lem:classone}
then reads $C_j=\ee^{-\gamma}(1-\xi/p_j)$ for $j\ge1$. Thus \eqref{eq:psi}
gives exactly $\Psi_G$ at $\xi=0$ and $\Psi_g$ at $\xi=1$.
Let $\sigma_j$ be the slopes obtained from
$0,1-1/p_1,1-1/p_2,\ldots$ by the rule preceding \eqref{eq:entropy}.
The first slope is $1/2$. The first two differences which have
to be averaged are $1/11-1/13$ and $1/13-1/17$, giving
$\sigma_6=\sigma_7=(1/11-1/17)/2$. It suffices to compare
chords up to the tenth prime. Indeed for $0\le m\le5$ and
$n\ge11$ the chord from $m$ to $n$ has slope at most
$1/(p_m(11-m))$, with $p_0=1$ here, less than the slope
selected at $m$. Write
\begin{equation}\label{eq:Qentropy}
 \QR=-\sum_{j\ge1}\sigma_j\log\sigma_j,\qquad
 \cH(\xi)=h_2(\xi/2)+\xi(\QR-\log 2).
\end{equation}

\begin{corollary}\label{cor:rationaljoint}
Assume \eqref{eq:D} and \eqref{eq:range}. Uniformly for $0\le\xi\le1$,
\begin{equation}\label{eq:rationalintro}
 -\log\Px(g>\xi y,\ G>y)
 =\ee^{-\gamma}H\big(\log y+3\log_2 y+2+\gamma+\ee^{-\gamma}/2+\cH(\xi)\big)+O(\err).
\end{equation}
\end{corollary}
\begin{proof}
Since $d=1$ and $p_\xi=\xi/2$, \eqref{eq:smallxi} holds on $[0,1]$.
At $\xi=1$ it gives $\mathcal S_{\Q}=2(\QR-\log2)$, whence
\eqref{eq:Qentropy}. Now apply Theorem~\ref{th:tail} with
$c=c_1=\ee^{-\gamma}$.
\end{proof}

\begin{proof}[Proof of Theorem~\ref{th:rational}]
Take $\xi=0,1$ in Corollary~\ref{cor:rationaljoint}. We obtain
\eqref{eq:common} and, by subtraction, \eqref{eq:ratio} with
coefficient $\ee^{-\gamma}\QR$. The two sequences have the same limit $\ee^{-\gamma}$,
and $\cH(0)=0$. The comparison following Lemma~\ref{lem:entropy}
therefore gives
\begin{equation}\label{eq:kapseries}
 \kappa=\kappa_\Q(1)=\ee^{-\gamma}\QR=-\ee^{-\gamma}\sum_{j\ge1}\sigma_j\log\sigma_j.
\end{equation}
Since $0<\sigma_1=1/2<1$, this is positive.
\end{proof}

\section{Primitive roots and complete splitting}\label{sec:arithmetic}

Fix $C'=5+\max_C a_C$ and put $U=C'y$. In counting split
primes we omit those of residue characteristic at most $U$,
keeping the denominator in $\Px$ unchanged. The proportion
omitted is $x^{-1+o(1)}$, since $y\ll\log x\log\log x$ by
\eqref{eq:range}. For the joint tail put
\begin{equation}\label{eq:cut}
 T=3+2\ee^{-\gamma},\quad Z=TH,\quad
 \epsilon=(\log y)^{-2},\quad w=\epsilon H,\quad \delta=\log_2 y/\log y .
\end{equation}
Here and below $\ell$ denotes a rational prime. We have
$Z^2>U$ and $(\log y)^3=o(Z)$. Put
$\sieveprod(v)=\prod_{\ell\le v}(1-1/\ell)$. By Mertens' theorem
\begin{equation}\label{eq:reciprocal}
      \sum_{w<\ell\le U}\ell^{-1}\ll\log_2 y/\log y .
\end{equation}
Indeed $\log U=\log y+O_K(1)$ and $\log w=\log y-5\log_2 y$.

\subsection{Generators of the same ideal}
For $\bar\beta\in A_\p$ write $I_\p(\beta)=[A_\p:\langle\bar\beta\rangle]$.
A prime $\ell$ divides $I_\p(\beta)$ precisely when $\ell\mid q-1$
and $\bar\beta\in A_\p^\ell$. Away from $\ell$ and the support
of $(\beta)$ this is equivalent to complete splitting in
$K(\zeta_\ell,\beta^{1/\ell})$, where $\zeta_\ell$ is a primitive
$\ell$th root of unity. Indeed the residue field contains
$\mu_\ell$ precisely when $\ell\mid q-1$, and then a single
root of $X^\ell-\bar\beta$ supplies all the roots. Simultaneous
divisibilities correspond to complete splitting in the compositum.

\begin{lemma}\label{lem:unit}
Let $\beta$ be a totally positive integer prime to $\p$, and put
\begin{equation}\label{eq:unitindex}
 m_\p=[A_\p:\overline{E^+}],\qquad
 \ell\mid m_\p\iff
 \big(\ell\mid q-1\ \text{and}\ \overline{E^+}\subseteq A_\p^\ell\big).
\end{equation}
The following assertions are equivalent.
\begin{enumerate}
\item Some totally positive generator of $(\beta)$ is primitive modulo $\p$.
\item The image of $\bar\beta$ generates $A_\p/\overline{E^+}$.
\item $(I_\p(\beta),m_\p)=1$.
\end{enumerate}
\end{lemma}
\begin{proof}
Write $A_\p=\langle u\rangle$, $\overline{E^+}=\langle u^{m_\p}\rangle$
and $\bar\beta=u^b$. This gives \eqref{eq:unitindex}. As
$I_\p(\beta)=(b,q-1)$, the second and third assertions both
amount to $(b,m_\p)=1$. The exponents of the associates are
$b+jm_\p$. For one of these to be prime to $q-1$ we must have
$(b,m_\p)=1$. Conversely, under this condition only the primes
dividing $q-1$ but not $m_\p$ remain to be avoided. Each excludes
one residue class of $j$, so the Chinese remainder theorem
gives a suitable $j$.
\end{proof}

In particular, if no totally positive associate of $\beta$ is
primitive, some prime divides the indices of them all.

\subsection{Multiples of a large prime ideal}
List as $\q_1,\ldots,\q_k$ the prime ideals of degree one which
in their respective narrow classes $C$ satisfy $Z<\N\q_i\le b_Cy$,
and put $t_i=\N\q_i/y$. For $\q_i\in C$ choose a totally positive
generator $\alpha_i$ of $\q_i\ai_C$. For each integral ideal
$\bi\in C^{-1}$ with $\N\bi\le C'(\log y)^3$ choose a totally positive
generator $\rho_{C,\bi}$ of $\bi\ai_C^{-1}$, with
$\rho_{C,\ai_C}=1$. This covers every $\bi\in\cB_C(t_i)$ since
$t_i>T/(\log y)^3$.
Let $\mathcal U$ consist of $1$ and a fixed set of generators
of $E^+$, including generators of its torsion subgroup.
For the upper bound we use representatives of the form
\begin{equation}\label{eq:reps}
        \beta=\alpha_i\rho_{C,\bi}\eta,\qquad
            \bi\in\cB_C(t_i),\quad \eta\in\mathcal U .
\end{equation}
For $t_i<\delta$ we use only $\alpha_i$ in the upper bound.
We may arrange that $\max_\sigma|\sigma\beta|\ll_K y^{1/n}$
for every $\beta$ in \eqref{eq:reps}. Indeed, by Dirichlet's
unit theorem, every narrowly principal fractional ideal
$\mathfrak d$ has a totally positive generator all of whose
conjugates are $\ll_K(\N\mathfrak d)^{1/n}$ in absolute value.
Apply this to $\q_i\ai_C$ and $\bi\ai_C^{-1}$ separately, recalling
that $\mathcal U$ is fixed. Since $(\beta)=\q_i\bi$, each
$\beta$ is integral, and since $\N\bi\ll_K (\log y)^3=o(Z)$,
\begin{equation}\label{eq:marker}
 v_{\q_j}(\beta)=\ind_{i=j}.
\end{equation}
In any relation modulo $\ell$th powers between the multipliers
$\rho_{C,\bi}\eta$ and one representative per index, valuation
at $\q_i$ forces the exponent of the $i$th representative to be
divisible by $\ell$. The argument holds over every extension
unramified at the $\q_i$.

Let $m_i^*$ count the representatives in \eqref{eq:reps} for
$\q_i$. Ideal counting and the prime number theorem give
\begin{equation}\label{eq:rowcounts}
 k\ll y/\log y,\qquad m_i^*\ll 1+1/t_i,\qquad
 B_*=\sum_i m_i^*\ll y \log_2 y/\log y .
\end{equation}
Indeed there are $O_K(1+1/t_i)$ possible cofactors, at most $n$
prime ideals of any given prime norm, and
$\sum_{Z<p\le U}1/p\ll\log_2 y/\log y$.

Let $S$ consist of the primes of $K$ above rational primes
$\le Z$. Since $Z^2>U$, a relevant ideal not supported on $S$
has just one prime factor outside $S$, of degree one and
multiplicity one. Such ideals are therefore precisely the
$\q_i\bi$ with $\bi\in\cB_C(t_i)$, each counted once.
Put $A_{i,V}=A_{C,V}(t_i)$ and let $M_\delta(V)$ be defined by
restricting the integrals for $M(V)$ to $t\ge\delta$. Uniformly
in $\xi$ and $V$, we have
\begin{equation}\label{eq:pnt}
 \begin{aligned}
 k&=\frac{c\ee^\gamma y}{\log y}+\frac{c_1\ee^\gamma y}{(\log y)^2}+O(y/(\log y)^3),\\
 \sum_{i:t_i\ge\delta}A_{i,V}&=\frac{\ee^\gamma y}{\log y}M_\delta(V)+O(y/(\log y)^2).
 \end{aligned}
\end{equation}
Each count involves one interval per narrow class. Chebotarev
in the fixed narrow Hilbert class field gives
$\Li(u)/\htop+O_K(\sqrt u\log^2(2u))$ prime ideals of degree one
in each class up to $u\ge2$, since those of higher degree
contribute $O_K(\sqrt u)$. The endpoint errors are thus
$O_K(\sqrt y\log^2(2y))$, even at a closed lower endpoint, as
at most $n$ prime ideals have a given prime norm.
In the integral put $u=ty$ and use
\[
 \frac{1}{\log u}=\frac1{\log y}-\frac{\log t}{(\log y)^2}
                     +O\left(\frac{\log^2t}{(\log y)^3}\right)
                  \qquad(Z/y\le t\le1).
\]
The integral of the remainder with respect to $t$ is $O((\log y)^{-3})$.
Extending the first two integrals down to zero costs $O(y/(\log y)^3)$
at most, even when $b_C<Z/y$. Finally
$\int_0^{b_C}(-\log t)\dd t=b_C(1-\log b_C)$ gives the coefficient
$c_1$. The bounds are uniform in the endpoints, hence in $\xi$
and $V$.

\subsection{Uniformity of the Chebotarev estimates}
For a finite Galois extension $M/K$ write $n_M=[M:\Q]$ and
let $\pi_{\spc}(x,M/K)$ count the unramified prime ideals of $K$
of norm at most $x$ that split completely in $M$. Under \eqref{eq:D},
\begin{equation}\label{eq:cheb}
 \pi_{\spc}(x,M/K)=\frac{\Li(x)}{[M:K]}+
 O_K\left(\sqrt x\log^2(2x)\big(1+n_M^{-1}\log|D_M|\big)\right).
\end{equation}
Here $D_M$ is the absolute discriminant and
$\Li(x)=\int_2^x\dd t/\log t$. Indeed the identity class in
Serre \cite[Th\'eor\`eme~4]{Serre}, refining Lagarias and Odlyzko
\cite{LO}, or in Greni\'e and Molteni \cite[Corollary~1.2]{GM},
gives an error
\[
   \ll\frac{\sqrt x}{[M:K]}
              \big(\log |D_M|+n_M\log(2x)\big).
\]
Since $n_M/[M:K]=n$, this proves \eqref{eq:cheb}. Even for
extensions of large degree only the logarithm of the root
discriminant enters the error.

For $\mathfrak P\mid p$
in $M$ with ramification index $e$ and residue degree $f$,
the local different has exponent at most $e-1+ev_p(e)$
\cite{Neukirch}. Indeed, over the maximal unramified subfield
a uniformiser has an Eisenstein polynomial of degree $e$.
Its derivative at the uniformiser generates the different.
The nonzero terms in the derivative have distinct valuations
modulo $e$, so the valuation of the sum is at most that of the
leading term, namely $e-1+ev_p(e)$. Multiplying by $f$, summing over
$\mathfrak P\mid p$ and using $\sum ef=n_M$ gives
\begin{equation}\label{eq:rd}
 \frac{\log |D_M|}{n_M}\le
 \sum_{p\ {\rm ramified\ in}\ M/\Q}(\log p+\log n_M).
\end{equation}
For the fields obtained from
\eqref{eq:reps}, the unit and cofactor conditions below and
additional prime exponents with product $\le x^{3/8}$,
we have uniformly
\[
 \log n_M\ll_K\logx^5,\qquad
 n_M^{-1}\log |D_M|\ll_K\logx^7 .
\]
Indeed $U\le\logx^2$ for large $x$. There are $O_K(U)$
radicands by \eqref{eq:rowcounts}, ideal counting and the
$S$-unit theorem. Prime orders up to $U$ contribute
$O_K(U\sum_{\ell\le U}\log\ell)=O_K(U^2)$ to $\log n_M$.
The extra exponents, counted with repetitions, contribute
$O(\logx)$. Every radicand is a unit outside the primes
above $p\le U$, and adjoining an $m$th root of a local unit is
unramified when $m$ is prime to the residue characteristic. Thus only
$O_K(U+\logx)$ rational primes can ramify, all of logarithm
$O(\logx)$. Now apply \eqref{eq:rd}.

Write $\mathcal I(x)=(x_0,x]$ and take $\Li(0)=0$. Apply
\eqref{eq:cheb} at the two endpoints, omitting $x_0$ if zero,
and divide by $\pi_K(x)-\pi_K(x_0)\asymp_K x/\logx$. Using
\eqref{eq:cheb} with $M=K$ for this denominator, we obtain
\begin{equation}\label{eq:arerror}
 \Px(\p\text{ splits completely in }M)
  =[M:K]^{-1}+O_K\big(x^{-1/2}\logx^{10}\big).
\end{equation}
The error covers the omission of $O_K(U+\logx)$ prime ideals
above the excluded characteristics. It is uniform in the
intersection, before multiplication by any sieve coefficient.

Consider $N$ divisibility conditions. Suppose the error for
each intersection, including the empty one, is at most $\Delta$.
By inclusion--exclusion the error when precisely the conditions
in $S$ hold is at most $2^{N-|S|}\Delta$. Summing over $S$ gives
$3^N\Delta$, also valid on combining cases. For large $N$ we
shall use a sieve polynomial.

\subsection{Independence and large prime divisors}\label{sec:large}
We recall two facts about radical extensions. Let $L_0/K$ be
a finite Galois extension containing $\zeta_\ell$. Fix an
automorphism of $L_0/K$ which fixes $\zeta_\ell$ and choose a
lift uniformly to a field obtained by adjoining $\ell$th roots
of elements of $K^\times$.
The quotients of the images of the roots by the roots themselves
are independent and uniform on $\mu_\ell$ for any list independent
in $L_0^\times/L_0^{\times\ell}$. Indeed, the lifts form a coset
of the group over $L_0$, and the assertion follows from the Kummer
pairing \cite{Neukirch}. It holds simultaneously for distinct primes
$\ell$ because the corresponding degrees over $L_0$ are coprime.
If Frobenius moves $\zeta_\ell$, then $\ell\nmid q-1$, so that
$\ell$ divides none of the indices.

If $L_0=K(\zeta_m)$, $\ell\mid m$ and $[K(\zeta_\ell):K]=\ell-1>1$,
independence in $K^\times/K^{\times\ell}$ suffices. Indeed, an
element $b$ which is not an $\ell$th power stays so over
$K(\zeta_\ell)$ by taking norms. The extension
$K(\zeta_\ell,b^{1/\ell})/K$ is nonabelian since the cyclotomic
character gives the conjugation action on the subgroup of order
$\ell$. Hence it cannot lie in $L_0$. Apply this to all nontrivial
products of the given classes. The degree hypothesis holds for
all sufficiently large $\ell$ by total ramification at $\ell$,
and over $\Q$ for every odd $\ell$.

In the following estimate the number of elements and the lower
bound for the prime divisors may vary independently. Divide
$M$ nonzero integers of $K$ into sets of sizes $m_i$.
Suppose that they satisfy \eqref{eq:marker} for distinct prime
ideals $\q_i$, and that $M$ and the absolute values of all
their conjugates are at most $(\log x)^B$, with $B$ fixed.
Omit the prime divisors of the elements. Write $\mathcal J(\ell)$
for the set of $i$ for which some element of the $i$th set has
residual index divisible by $\ell$.

Select one element at each of $j$ distinct indices and prescribe a
prime divisor $p'_i>V$ of its residual index, where $V\to\infty$.
Write $B'=\prod p'_i$, repetitions included. The density of this
intersection is
\begin{equation}\label{eq:extra}
                         \frac1{B'\varphi(\rad B')}.
\end{equation}
Since $K$ is unramified at these primes, inertia gives the full
cyclotomic degree $\varphi(\rad B')$. For an exponent occurring
$h$ times, \eqref{eq:marker} and the nonabelian argument above
give radical degree $(p'_i)^h$, even if $p'_i$ is the norm of
a selected ideal. For $B'\le x^{3/8}$
the arithmetic error is $x^{-1/2+o(1)}$ by \eqref{eq:cheb}
and \eqref{eq:rd}. Indeed the logarithm of the degree is
$O_B(\log x)$ and at most $O_{K,B}(M\log\log x+\log x)$
rational primes can ramify. In counting an intersection, the
residue characteristic cannot equal a specified $p'_i$ since
$p'_i\mid q-1$. Omitting the divisors of all the elements costs
$x^{-1+o(1)}$.

\begin{lemma}\label{lem:large}
Assume \eqref{eq:D}. For $1\le t\le M$ put
$\mathcal J=\bigcup_{V<\ell\le x^{1/3}}\mathcal J(\ell)$.
Except on a set of probability
\begin{equation}\label{eq:largeerror}
 \ll_{K,B} x^{-1/9+o(1)}+
  (x^{-7/80+o(1)}+x^{-1/96})(C M)^t+(M/V)^t ,
\end{equation}
where $C$ is absolute, the following assertions hold.
\begin{enumerate}
\item For $\ell>x^{1/3}$ one has $|\mathcal J(\ell)|\le2$ and
$|\bigcup_{\ell>x^{1/3}}\mathcal J(\ell)|\le4$.
\item $|\mathcal J|<t$. Every assignment $V<p'_i\le x^{1/3}$
with $i\in\mathcal J(p'_i)$ on any subset of $\mathcal J$ has
$\prod_i p'_i<x^{1/24}$.
\end{enumerate}
For arbitrary $j\ge1$, with $B'=\prod_{i=1}^j p'_i$,
\begin{equation}\label{eq:sumseries}
 \sum_{p'_1,\ldots,p'_j>V}\frac1{B'\varphi(\rad B')}
                    \ll j! V^{-j}.
\end{equation}
\end{lemma}
\begin{proof}
At most two primes $\ell>x^{1/3}$ divide $q-1$. If three
elements from distinct sets have indices divisible by one such
$\ell$, they belong modulo $\p$ to a subgroup of order $<x^{2/3}$.
As in Gupta and Murty \cite{GuptaMurty}, take products of the
three elements with exponents between $0$ and $R=\lceil x^{2/9}\rceil$.
Two products coincide modulo $\p$. Cancelling common factors gives
a nonzero difference by \eqref{eq:marker}, determined by three
signed exponents of absolute value at most $R$. Its absolute norm
has logarithm $O_{K,B}(R\log\log x)$. This accounts for
$O_{K,B}(M^3R^4\log\log x)=x^{8/9+o(1)}$ prime ideals.

To allow repeated primes take independent Bernoulli variables
$Z_p$ of means $1/(p-1)$ and put $S_\sigma=\sum_{p>V}Z_p p^{\sigma-1}$
for $\sigma=0,1/4$. Then
\begin{equation}\label{eq:repeat}
 \sum_{p'_1,\ldots,p'_j>V}
       \frac{(B')^\sigma}{B'\varphi(\rad B')}=\E S_\sigma^j,\qquad
 \E\exp(V^{1-\sigma} S_\sigma)\ll1 .
\end{equation}
The identity uses $Z_p^h=Z_p$ for $h\ge1$. Since
$(V/p)^{1-\sigma}\le1$, the logarithm of the second mean in
\eqref{eq:repeat} is $\ll V^{1-\sigma}\sum_{p>V}p^{\sigma-2}\ll1$.
Thus $\E S_\sigma^j\ll j! V^{-j(1-\sigma)}$, giving
\eqref{eq:sumseries}. There are at most
\begin{equation}\label{eq:rowfactor}
                   \sum_{|I|=j}\prod_{i\in I}m_i\le M^j/j!
\end{equation}
choices of the indices and elements, in increasing order of index.

We may assume $M\le V$ since otherwise \eqref{eq:largeerror}
is trivial. Put $h=\lceil t\rceil$. If $|\mathcal J|\ge t$,
choose one divisibility at each of $h$ indices. Otherwise take
an assignment violating the product bound. In either case stop
at $h$ factors or as soon as the product reaches $x^{1/24}$.
Thus $j\le h$ and $B'\le x^{1/24+1/3}=x^{3/8}$. Weighting by
$(x^{3/8}/B')^{11/10}$ bounds the number of tuples by
$x^{33/80}\zeta(11/10)^j$.
By \eqref{eq:rowfactor} the arithmetic error is
$\ll x^{-7/80+o(1)}(CM)^t$ since $h<t+1$ and $M=x^{o(1)}$.

For $B'\ge x^{1/24}$ insert $x^{-1/96}(B')^{1/4}\ge1$.
By \eqref{eq:repeat} and \eqref{eq:rowfactor} the main terms
are $\ll x^{-1/96}\sum_{j\le h}(M/V^{3/4})^j
\ll x^{-1/96}(CM)^t$ since $M/V^{3/4}\le M^{1/4}$ and $h\le2t$.
Otherwise $j=h$, giving $\ll(M/V)^h\le(M/V)^t$.
\end{proof}

\subsection{The leading term for small \texorpdfstring{$y$}{y}}\label{sec:first}
The following estimate suffices for the mean values.

\begin{proposition}\label{prop:first}
Assume \eqref{eq:D}. Uniformly for $0\le\xi\le1$ and
$y\le\sqrt{\log x}$, as $x,y\to\infty$,
\begin{equation}\label{eq:first}
             -\log\Px(\cA_\xi)=(c+o(1))Y .
\end{equation}
\end{proposition}
\begin{proof}
There are $N\le k\pi(y)\ll y^2/(\log y)^2=o(\log x)$ conditions
$\ell\mid I_\p(\alpha_i)$ with $\ell\le y$. By \eqref{eq:arerror}
and the observation following it we may count automorphisms
of the compositum in place of prime ideals, with total error
$3^Nx^{-1/2+o(1)}=x^{-1/2+o(1)}$ in the proportion. This holds
also with the additional splitting condition used below.

For the upper bound set $V=y/\sqrt{\log y}$ and use only
$\alpha_i$ with $\N\q_i>V$. Their number is
$m=(c\ee^\gamma+o(1))y/\log y$ by \eqref{eq:pnt}, since the number discarded
is $O_K(V/\log V)$. Let $S'$ count those whose index has no prime
factor $\le V$. Fix the action on the $\zeta_\ell$ for
$\ell\le V$. The resulting cyclotomic field is unramified at
the chosen $\q_i$. If $\zeta_\ell$ is fixed, the $m$ conditions
$\ell\mid I_\p(\alpha_i)$ are independent by \eqref{eq:marker},
each of probability $1/\ell$. Otherwise none holds. The radical
degrees for distinct $\ell$ are coprime. Thus each $\alpha_i$
remains independently with probability at least $\sieveprod(V)$,
and $S'$ has mean at least $\mu=m\sieveprod(V)=(c+o(1))Y$.

Apply Lemma~\ref{lem:large} to these $m$ elements, one per set,
with $t=\lceil Y/\sqrt{\log_2 y}\rceil$. For any fixed $A>0$,
\eqref{eq:largeerror} is $O(\ee^{-AY})$ since
$m/V\ll (\log y)^{-1/2}$ and $t\log(2m)=o(\log x)$.
Off this exceptional set $\cA_\xi$ implies $S'\le t+4=h$,
say. For $v=\log(\mu/h)>0$ the mean of $\ee^{-vS'}$ over the
Galois group is at most $\exp(-\mu(1-\ee^{-v}))$. Hence
\[
 \Px(\cA_\xi)\le
 \exp\{-\mu+h+h\log(\mu/h)\}+O(\ee^{-AY}+x^{-1/2+o(1)}).
\]
Here $h=o(\mu)$ uniformly since $c\ge\lambda_G$. Take $A>\ee^{-\gamma}$.

For the lower bound return to all $k$ ideals. Put $u=H/(\log y)^4$.
Over $K$ form the field $F_0$ by adjoining the square roots
of generators of the totally positive $S$-units, and, for every
$\ell\le u$, the roots of unity $\zeta_\ell$ and the $\ell$th
roots of generators of $E^+$ and of all the $\rho_{C,\bi}$ with
$\N\bi\le C'(\log y)^3$. Include torsion in both generating sets.
The field is Galois over $K$ and unramified at the $\q_i$,
since all radicands are $S$-units and the exponents are supported
on primes $\le Z$. By the $S$-unit theorem and ideal counting,
\begin{equation}\label{eq:basicfield}
 \log[F_0:K]\ll_K 1+\pi(Z)+(1+(\log y)^3)u\ll_K H/\log y .
\end{equation}
At a prime splitting completely in $F_0$ all totally positive
generators of ideals supported on $S$ are squares. Every totally
positive generator of $\q_i\bi$ is $\alpha_i\rho_{C,\bi}\eta$
for some $\eta\in E^+$. The last two factors are $\ell$th powers
for every $\ell\le u$. Hence it suffices that each $I_\p(\alpha_i)$
have a prime divisor at most $u$. By \eqref{eq:marker} the
divisibilities over $F_0$ are independent. Thus
\[
 \Px(\cA_\xi)\ge
 [F_0:K]^{-1}(1-\sieveprod(u))^k-O(x^{-1/2+o(1)})
              =\exp\{-(c+o(1))Y\}.
\]
Indeed $\log u=\log y+O(\log_2 y)$ and $k\sieveprod(u)^2=o(Y)$.
\end{proof}

\section{Limiting densities and mean values}\label{sec:limits}

\subsection{The density for fixed bounds}
For fixed $b_0,b_1\ge0$ list, without repetition, the narrowly
principal integral ideals of norm $\le b_0$ or of prime norm
$\le b_1$. For each choose a totally positive generator $\beta_i$
and put $W_i=\langle E^+,\beta_i\rangle$. By Lemma~\ref{lem:unit},
for $\p\nmid\beta_i$ the ideal has a primitive totally positive
generator modulo $\p$ if and only if $\overline{W_i}=A_\p$.
A group of rank zero is finite and can generate $A_\p$ only
when $q-1\le |W_i|$. Omit these groups, which affect only
finitely many primes, and call the others $W_1,\ldots,W_m$.
We reduce a group only at primes away from the support of
its generators.

For one group this is the index-one case of Lenstra's theorem
\cite[Theorem~3.1]{Lenstra}. For intersections of radical
extensions and simultaneous primitive roots over $\Q$ see
\cite{LMS,MS}, and for simultaneous indices over number fields
see \cite{JP,JPS}. We retain both bounds in the formula.

For a nonempty $J\subseteq\{1,\ldots,m\}$ and a tuple of squarefree
positive integers $(d_i)_{i\in J}$ let
\[
 D=\lcm_{i\in J}d_i,\qquad
 F_J(\boldsymbol d)=K(\zeta_D,W_i^{1/d_i}:i\in J).
\]
It suffices to adjoin roots of generators. With $\muar$ denoting
the M\"obius function, we claim that
\begin{equation}\label{eq:density}
 \begin{split}
 \delta_K(b_0,b_1)&=\lim_{x\to\infty}\Px(g_K>b_0,\ G_K>b_1)\\
 &=1+\sum_{\varnothing\ne J\subseteq\{1,\ldots,m\}}(-1)^{|J|}
    \sum_{(d_i)_{i\in J}}
       \frac{\prod_{i\in J}\muar(d_i)}
            {[F_J(\boldsymbol d):K]} .
 \end{split}
\end{equation}
Restricting the prime divisors of $[A_\p:\overline{W_i}]$
under consideration to $\ell\le z$, inclusion--exclusion over $i$
and then over $\ell$ gives the right side with
$d_i\mid\prod_{\ell\le z}\ell$. Indeed, apart from finitely
many primes, the simultaneous divisibilities by $d_i$ are
equivalent to complete splitting in $F_J(\boldsymbol d)$.

Choose a nontorsion integral element $c_i\in W_i$ for each $i$.
By valuations or the unit theorem it is not an $\ell$th power
in $K$ for large $\ell$, and Section~\ref{sec:large}
gives the same over $K(\zeta_D)$ for $\ell\mid D$. Taking one
such $c_i$ with $\ell\mid d_i$ for each large $\ell\mid D$
gives subextensions of degree $\ell$ over $K(\zeta_D)$. Their
degrees multiply since they are coprime. Together with
$[K(\zeta_D):K]\ge\varphi(D)/n$ this gives
$[F_J(\boldsymbol d):K]\gg D\varphi(D)$, with the constant
depending on the groups. There are $(2^{|J|}-1)^{\omega(D)}$
tuples for each squarefree $D$. Absolute convergence follows from
\[
  \sum_{D\ {\rm squarefree}}
    \frac{(2^{|J|}-1)^{\omega(D)}}{D\varphi(D)}
       =\prod_\ell\left(1+\frac{2^{|J|}-1}{\ell(\ell-1)}\right)
         <\infty.
\]
We use this argument only for fixed groups.

\subsection{Large prime divisors of the indices}\label{sec:remove}
We estimate the probability that some $[A_\p:\overline{W_i}]$
has a prime divisor greater than $z$. Suppose that the ideals
have norm $\le B$, where $B\ge2$, that $m\ll_K B$ and that
$\max_\sigma|\sigma c_i|\le(2B)^{O_K(1)}$.
Take $z\ge C_K\log(2B)$ with $C_K$ sufficiently large. No $c_i$
is an $\ell$th power in $K$ for $\ell>z$. Indeed a nonunit has a
positive valuation $\ll_K\log(2B)$, and for a unit the exponents
of the fundamental units satisfy the same bound.
Primes dividing some $c_i$ or $\beta_i$ may be omitted at a
cost of $O_K(B\log(2B)/\pi_K(x))$. Since
$\ell\mid[A_\p:\overline{W_i}]$ implies $\ell\mid I_\p(c_i)$,
we may use Hooley's three ranges \cite{Hooley}. Only the first
and last require summation over $i$.
\begin{enumerate}
\item For $z<\ell\le\sqrt x/\logx^{10}$ the field
$K(\zeta_\ell,c_i^{1/\ell})$ has degree $\gg_K\ell^2$ over $K$.
Its root discriminant has logarithm $O_K(\logx\log(2B))$ by the
bound preceding \eqref{eq:arerror}, since only $O_K(\log(2B))$
primes can ramify. For a fixed $i$ the main terms sum to
$O_K(\sum_{\ell>z}\ell^{-2})\ll_K1/(z\log z)$.
Each error in probability is
$O_K(x^{-1/2}\logx^4\log(2B))$ and there are at most
$\sqrt x/\logx^{10}$ of them. Thus \eqref{eq:cheb} gives a total proportion
\[
 \ll_K B\left(\frac1{z\log z}+\frac{\log(2B)}{\logx^6}\right).
\]
\item For $\sqrt x/\logx^{10}<\ell\le\sqrt x\,\logx^2$ omit
the $O_K(\sqrt x)$ prime ideals of higher degree. In degree
one the rational prime $p$ below $\p$ satisfies
$p\equiv1\bmod\ell$, a condition independent of $i$.
By the Brun--Titchmarsh inequality \cite{MV} there are
$O(x/(\ell\logx))$ such primes, since $\log(x/\ell)\gg\logx$.
At most $n$ ideals lie above each. The proportion is therefore
bounded, without a factor $m$, by
\[
 \ll_K\sum_{\sqrt x/\logx^{10}<\ell\le\sqrt x\,\logx^2}\frac1\ell
       \ll_K\frac{\logx_2}{\logx}.
\]
\item For $\ell>\sqrt x\,\logx^2$ the order of $\bar c_i$ is
at most $\sqrt x/\logx^2$. Thus $\p$ divides the nonzero product
$\prod_i\prod_{j\le\sqrt x/\logx^2}(c_i^j-1)$. Its absolute norm
has logarithm $O_K(B\log(2B)x/\logx^4)$, giving a proportion
$O_K(B\log(2B)/\logx^3)$.
\end{enumerate}
Both choices of $\mathcal I(x)$ give the same bounds. Thus for
$2\le B\le\logx$ and $z\ge C_K\log(2B)$ the probability that
the truncated and full lists differ, including the omitted primes, is
\begin{equation}\label{eq:restore}
 \ll_K\frac{B}{z\log z}+\frac{\logx_2}{\logx}
                         +\frac{B\log(2B)}{\logx^3}.
\end{equation}
Each entry of the list records whether $\overline{W_i}=A_\p$.
In the truncated list we require only that the index have no
prime divisor $\le z$. The bound remains valid when the first
range is empty. Taking $x\to\infty$ with the groups and $z$
fixed, then $z\to\infty$, proves \eqref{eq:density}.

\subsection{A weighted form of Selberg's sieve}\label{sec:quadratic}
For both ray classes and power residues we need a relative
error in the sifted count and a bound for the sum of the
absolute values of the sieve coefficients.

Let $X_i$ be the coordinate functions on $\{0,1\}^n$. Write
$X_J=\prod_{i\in J}X_i$ and reduce polynomials by $X_i^2=X_i$.
For $P=\sum_J a_J X_J$ and $b\ge1$ put
$\|P\|_b=\sum_J|a_J|b^{|J|}$. This norm is submultiplicative.
Under $\PP_0$ let the $X_i$ be independent with
$\PP_0(X_i=1)=r_i<1$. Write $\E_0$ for the corresponding
mean and $P_0=\prod_i(1-r_i)$.

\begin{proposition}\label{prop:square}
Choose weights $w_i\ge1$ and numbers $\alpha>0$, $D>1$. Put
\[
 B=\sum_i r_i(w_i^\alpha-1),\qquad \eta=\ee^B D^{-\alpha}.
\]
If $\eta\le1/2$, there are polynomials $P^-,P^+$ such that
\begin{equation}\label{eq:bon}
 P^-\le\ind_{\sum X_i=0}\le P^+,\qquad
 \E_0(P^+-P^-)\le 4B\eta P_0 .
\end{equation}
For every $s>0$ and $b\ge1$ both polynomials satisfy
\begin{equation}\label{eq:coef}
 \|P^\pm\|_b\le
 4(1+nb)D^{2s}\exp\left(2(b+1)\sum_i w_i^{-s}\right).
\end{equation}
Thus if a positive measure $\mu$ satisfies
$|\mu(X_J)-\omega\E_0 X_J|\le\Delta b^{|J|}$ for every $J$,
including $\varnothing$, then
\begin{equation}\label{eq:squaretransfer}
 |\mu(\sum X_i=0)-\omega P_0|
 \le 4\omega B\eta P_0+\Delta\max_\pm\|P^\pm\|_b
 \qquad(\omega\ge0).
\end{equation}
\end{proposition}

\begin{proof}
We use Selberg's square and its lower bound variant
\cite[Chapter~7]{FI}. Let $u$ be a real function of subsets
and write $S=\{i:X_i=1\}$, $S_i=S\setminus\{i\}$. Put
\[
 F=\sum_J u(J)\prod_{i\in J}(r_i-X_i)\prod_{i\notin J}(1-r_i),
 \qquad m=F(0)=\E_0 u(S).
\]
The value $u\equiv1$ gives the exact indicator.
Orthogonality of the centred products gives the two identities
\begin{equation}\label{eq:boundarysquare}
 \begin{aligned}
 \E_0 F^2&=P_0\E_0 u(S)^2,\\
 \E_0(X_iF^2)&=P_0r_i(1-r_i)
             \E_0\{u(S_i)-u(S_i\cup\{i\})\}^2.
 \end{aligned}
\end{equation}
Indeed $\E_0(r_j-X_j)^2=r_j(1-r_j)$, so the diagonal term
for $J$ in the first identity is $P_0\PP_0(S=J)u(J)^2$.
For the second put $X_i=1$ first. The terms for $J$ and
$J\cup\{i\}$, $i\notin J$, combine to give the factor
$(1-r_i)(u(J)-u(J\cup\{i\}))$. Apply the first identity to
the remaining coordinates and multiply by $r_i$.

For $m\ne0$ take
\[
 P^+=F^2/m^2,\qquad P^-=(1-\textstyle\sum_i X_i)P^+ .
\]
Both equal one at the origin and $P^-\le0\le P^+$ elsewhere.
By \eqref{eq:boundarysquare}, the mean of $P^+-P^-$ divided
by $P_0$ is thus a weighted sum of squares of first differences
of $u$, divided by $m^2$.

Choose $u(J)=(1-(w_J/D)^\alpha)_+$, where
$w_J=\prod_{i\in J}w_i$. Since
$\E_0 w_S^\alpha=\prod_i(1+r_i(w_i^\alpha-1))\le\ee^B$,
we have $m\ge1-\eta$. The first difference at $S_i$ lies in
$[0,1]$ and is at most $(w_i^\alpha-1)(w_{S_i}/D)^\alpha$.
Its mean square is at most $(w_i^\alpha-1)\eta$. Summing gives
\eqref{eq:bon}. Finally
\[
 \|F\|_b\le\sum_{w_J<D}(b+1)^{|J|}
      \le D^s\prod_i(1+(b+1)w_i^{-s}).
\]
Submultiplicativity gives \eqref{eq:coef}. Integrate the two
bounds against $\mu$ and compare monomials to obtain
\eqref{eq:squaretransfer}.
\end{proof}

For $w_i$ running over primes up to $v$, $r_i=1/w_i$ and
$\alpha=1/\log v$, we have
$B\ll(\log v)^{-1}\sum_{p\le v}(\log p)/p\ll1$
although $\sum_i r_i\to\infty$.

\subsection{Truncated inclusion--exclusion}

\begin{lemma}\label{lem:outer}
Let $E_i$, $i\in I$, be a finite collection of events and $\mu$
a finite positive measure. Write $E_S=\bigcap_{i\in S}E_i$,
$E_\varnothing=\Omega$. Let $0\le p_i\le1$,
$p_S=\prod_{i\in S}p_i$ and $\lambda=\sum p_i$.
Suppose that for an odd positive integer $h$,
\[
 |\mu(E_S)-\omega p_S|\le\delta\omega p_S+\Delta_S
            \quad (|S|\le h),
\]
where all error parameters and $\omega$ are nonnegative. Then
\begin{equation}\label{eq:outer}
 \left|\mu\left(\bigcap_i E_i^c\right)-\omega\prod_i(1-p_i)\right|
 \le\omega\left(\frac{\lambda^h}{h!}+\delta\ee^\lambda\right)
                     +\sum_{|S|\le h}\Delta_S .
\end{equation}
\end{lemma}
\begin{proof}
Apply the Bonferroni inequalities at $h-1$ and $h$. On replacing
$\mu(E_S)$ by $\omega p_S$, the bounds differ by
$\omega\sum_{|S|=h}p_S\le\omega\lambda^h/h!$. The error in either
is bounded by the sum of the given errors, and
$\sum_Sp_S=\prod_i(1+p_i)\le\ee^\lambda$.
\end{proof}

In applications $E_S$ splits into disjoint cases with main terms
summing to $\omega p_S$. In each case we impose the required
divisibilities before applying \eqref{eq:squaretransfer} to the
exclusions. If $4B\eta\le\delta$ throughout, the relative errors
contribute at most $\delta\omega p_S$. For $\Delta_S$ we sum
the last term of \eqref{eq:squaretransfer} over the cases.

\subsection{An individual bound for the least prime norm}
The classical unconditional bound for $g(p)$ is
$O_\varepsilon(p^{1/4+\varepsilon})$ \cite{Wang,Burgess}.
See \cite{FGG} for improvements depending on the factors of $p-1$.
For odd $p$ with $p-1$ a power of two, Ankeny's theorem \cite{Ankeny} gives
$G(p)=g(p)=n_2(p)\ll(\log p)^2$ under \eqref{eq:D}. For all odd
$p$, Shoup's argument \cite{Shoup} gives
$G(p)\ll(\log p)^2(\omega(p-1)\log(2\omega(p-1)))^4$ under the
same hypothesis \cite[Corollary~3.1 and the following remark]{Martin}.
For mean values over number fields see Hinz \cite{HinzAvg} and
for bounds on $g_K$ see Wang and Gong \cite{WG}. For the moments
we need only a fixed power of $\log(2q)$ for $G_K$. To secure
prime norm we sieve degree-one prime ideals in a ray class group.

\begin{lemma}\label{lem:crude}
Assume \eqref{eq:D}. For some $C_0=C_0(K)>0$ one has
$G_K(\p)\ll_K\log^{C_0}(2q)$ uniformly in $\p$.
\end{lemma}
\begin{proof}
Put $m=m_\p$ as in \eqref{eq:unitindex}. The narrow ray class
sequence gives
\[
 1\longrightarrow A_\p/\overline{E^+}
 \longrightarrow\Cl^+_\p(K)\longrightarrow\cC\longrightarrow 1 .
\]
The first map sends a residue class to the ray class of the
ideal generated by a totally positive lift. Two such lifts give
the same ray class precisely when the quotient of their residues
lies in $\overline{E^+}$. For $j\mid\rad m$ let $F_j$ be the
fixed field of $(A_\p/\overline{E^+})^j$ in the narrow ray
class field. Then
$[F_j:K]=\htop j$. Every character of $\operatorname{Gal}(F_j/K)$
has finite conductor dividing $\p$, so the conductor--discriminant
formula gives
$[F_j:K]^{-1}\log|D_{F_j}|\le\log|D_K|+\log q$.
Write the ray class of each narrowly principal prime ideal
$\q\ne\p$ as a power of a fixed generator of $A_\p/\overline{E^+}$.
The exponent is divisible by $j$ precisely when $\q$ splits
completely in $F_j$. By \eqref{eq:cheb} the number $A_j$ of such
$\q$ of degree one and norm $\le X$ is
\[
  A_j=\frac{\Li(X)}{\htop j}
              +O_K\big(\sqrt X\log^2(2X)\log(2q)\big).
\]
Omitting primes of higher degree and $\p$ changes the count by
$O_K(1+\sqrt X)$. Here $j=1$ counts all narrowly principal
degree-one prime ideals under consideration. By
Lemma~\ref{lem:unit} it suffices to find one $\q$ for which
the exponent is coprime to $m$.

Put $R=1+\omega(m)$. For each prime $\ell\mid m$ consider,
on the ideals counted by $A_1$, the indicator that $\ell$
divides the exponent. A product of these indicators for primes
with product $j$ counts exactly $A_j$ ideals. Apply
Proposition~\ref{prop:square} with counting measure,
$\omega=\Li(X)/\htop$, $r_\ell=1/\ell$ and
\[
 w_\ell=\min(\ell,R^2),\qquad \alpha=1/\log(2R),\qquad
 D=(2R)^A,\qquad b=1,\quad s=2 .
\]
The sum $B$ of that proposition is bounded absolutely. Indeed
$w_\ell^\alpha-1\ll\alpha\log w_\ell$,
$\sum_{\ell\le R^2}(\log\ell)/\ell\ll\log(2R)$, and there are
at most $R$ remaining terms, each $O(R^{-2})$ after multiplication
by $r_\ell$. Also $\sum w_\ell^{-2}\ll1$. Fix $A$ large
enough that $\eta\le1/2$ and $4B\eta<1/2$.
By \eqref{eq:squaretransfer} the number of acceptable ideals
is at least
\begin{equation}\label{eq:raylower}
  \frac{\Li(X)}{2\htop}\frac{\varphi(m)}m
            -O_K\left((2R)^{C_2}
              \sqrt X\log^2(2X)\log(2q)\right),
\end{equation}
with an absolute $C_2$. This includes the case $m=1$.
Mertens' theorem for the first $R-1$ primes gives
$\varphi(m)/m\gg1/\log(2R)$. As $R\ll\log(2q)$, taking
$X=\log^{C_0}(2q)$ with $C_0>2C_2+4$ makes the main term
dominant for large $q$. The finitely many exceptions are absorbed
in the implied constant.
\end{proof}

\subsection{Proof of Theorem~\ref{th:mom}}
Taking differences in both bounds in \eqref{eq:density}
gives $\nu(i,j)=\lim_{x\to\infty}\nu_x(i,j)$. To see that no
mass escapes, take $\xi=0$ in Proposition~\ref{prop:first}.
For some $c_0>0$ and $y_0$ we have
\begin{equation}\label{eq:tailbound}
  \Px(G_K>y)\le\exp(-c_0 y/(\log y)^2),\qquad
   y_0\le y\le v:=\sqrt{\logx}.
\end{equation}
Otherwise there would be a sequence of exceptions with
$y\to\infty$ in this range. For any integer $m\ge y_0$ let
$x\to\infty$ in $\sum_{i\le j\le m}\nu_x(i,j)=1-\Px(G_K>m)$.
Then let $m\to\infty$. The bound proves that $\nu$ has mass
one and finite moments of all orders.

For fixed $y$ only finitely many distinct $\cA_\xi$ occur.
Choose $x=x(y)$ so large that $y\le\sqrt{\log x}$ and
$\sup_\xi|\Px(\cA_\xi)-\nu(\cA_\xi)|\le\ee^{-y}$. Since
$\Px(\cA_\xi)\ge\exp(-C_KY)$ by Proposition~\ref{prop:first},
the logarithms differ by $O(\exp(C_KY-y))=o(1)$. Thus
\eqref{eq:first} holds for $\nu$, as does \eqref{eq:tail}
once Theorem~\ref{th:tail} is proved. Only \eqref{eq:first}
is needed here.

Fix $b\ge0$ and put $B=A\logx_2\logx_3^2$, $z=\logx/\logx_3^3$,
with $A=A(K,b)$ sufficiently large. The terms with $j>B$ in
\eqref{eq:variation} contribute $O_{K,b}(\logx^{-2})$.
Indeed $B/(\log B)^2\sim A\logx_2$. For $B<j\le v$ use
\eqref{eq:tailbound} at $j-1$. Half the exponent gives
$O(\logx^{-2})$ for large enough $A$ and the remaining factor
is summable against $j^b$. This treats all $j>B$ for $\nu$.
For $\nu_x$ the part $j>v$ is
$\ll_{K,b}\logx^{C_0 b}\exp(-c_0v/\log^2 v)$ by
Lemma~\ref{lem:crude}.

It remains to distinguish the pairs with $G_K\le B$. Group
the others into a single event. For the $O_K(B)$ ideals under
consideration omit groups of rank zero. For each proper ideal
choose $c_i$ as in Section~\ref{sec:arithmetic}, and for the
unit ideal, if retained, take a fixed nontorsion totally positive
unit. These choices satisfy the bounds in Section~\ref{sec:remove}.

Truncation at $z$ leaves
$m\pi(z)\ll_{K,A}\logx/\logx_3=o(\logx)$ divisibility conditions.
Away from residue characteristics $\le z$, each intersection
is a splitting condition in a field whose degree has logarithm
$O_K(B\pi(z)\log z)$. As $B<z$ for large $x$, the relative
ramification lies above primes $\le z$. Hence
\eqref{eq:cheb} and \eqref{eq:rd} give an error $x^{-1/2+o(1)}$
per intersection. Specifying which divisibilities hold determines
the truncated pair if the prime minimum is $\le B$, and tells
us when it is larger. Thus by the observation after \eqref{eq:arerror}
the sum of the absolute errors in the proportions is at most
$3^{m\pi(z)}x^{-1/2+o(1)}=x^{-1/2+o(1)}$.

Restoring the omitted divisibilities changes the outcome with
probability $O_{K,A}(\logx_2/\logx)$ by \eqref{eq:restore}.
The excluded residue characteristics $\le z$ contribute
$O_K(z/\pi_K(x))$, which is smaller.
For the limiting distribution hold $B,z$ fixed and let the norm
bound tend to infinity. Only the first range contributes, giving
\[
 \ll_K \frac{B}{z\log z}\ll_A\frac{\logx_3^5}{\logx}
                                 \ll_A\frac{\logx_2}{\logx}.
\]
A change on a set of proportion $\epsilon$ alters the sum of
the absolute differences by at most $2\epsilon$. The total error is
$O_{K,A}(\logx_2/\logx)$. Multiplication by $B^b$ on $j\le B$
and addition of the tails prove \eqref{eq:variation}.
Since $i^sj^t\le j^{s+t}$,
the mixed moments converge. Over $\Q$, splitting in $\Q(i)$ and
$\Q(\sqrt2)$ distinguishes the four odd classes modulo eight.
Adding these two conditions and treating $2$ separately proves
the last assertion of Theorem~\ref{th:mom}.

For use in Section~\ref{sec:two} we retain a little more
information. Over $\Q$ put
$D_u=\{\ell\le u:\ell\text{ odd prime},\ \ell\mid p-1\}$.
For fixed $u$ the limiting law of $(g,G,p\bmod8,D_u)$ exists by
the proof of \eqref{eq:density} with these finitely many
splitting conditions included. For $2\le u\le\logx$ the
resulting estimates give
\begin{equation}\label{eq:augmented}
 \sup_E|\Px(E)-\PP_\infty(E)|\ll\logx_2/\logx ,
\end{equation}
where $E$ ranges over events determined by this quadruple and
$\PP_\infty$ denotes the limit with $u$ held fixed. Indeed at
most $\pi(u)+2=o(\logx)$ further conditions occur. Adjoining
the corresponding roots of unity costs $O(u)$ in the logarithm
of the degree and introduces ramification only at primes
$\le\max(2,u)$. The bound for the total of the absolute
errors is still $3^{m\pi(z)+\pi(u)+2}x^{-1/2+o(1)}=x^{-1/2+o(1)}$.
The event in \eqref{eq:restore} is unchanged and the tails
$G>B$ are bounded as before with $b=0$, independently of $D_u$.
In particular no factor $2^{\pi(u)}$ multiplies
\eqref{eq:restore}.

For $K=\Q$, apply \eqref{eq:variation} with $b=1$ and sum the
two limiting tails. We obtain
\begin{equation}\label{eq:EM}
 \begin{aligned}
 \frac1{\pi(x)}\sum_{p\le x}g(p)
   &=\sum_{j\ge0}\delta_{\Q}(j,0)
          +O(\logx_2^2\logx_3^2/\logx),\\
 \frac1{\pi(x)}\sum_{p\le x}G(p)
   &=\sum_{j\ge0}\delta_{\Q}(0,j)
          +O(\logx_2^2\logx_3^2/\logx).
 \end{aligned}
\end{equation}
By \eqref{eq:tailbound} both series converge. For $W=g,G$
respectively they equal $\sum_{j\ge1}j\PP_\infty(W=j)$,
the two constants conjectured for prime moduli. This proves
both conjectures under \eqref{eq:D}.
\qed

\section{Simultaneous power residue conditions}\label{sec:sieve}

For the upper bound we change a representative at most once.
If just one prime $\ell$ in $(w,Z]$ divides $I_\p(\alpha_i)$,
multiplication by an $\ell$th power nonresidue removes this
divisor. The possible introduction of another prime divisor in
$(w,Z]$ contributes only to the quadratic error in \eqref{eq:rescue}.

\subsection{Ranks of the cofactor conditions}
We first compare ranks over $\Q$ and $\mathbb F_\ell$. The
restriction $t\ge\delta$ makes the comparison uniform.
\begin{lemma}\label{lem:rank}
Let $\ell>w$ and take any collection of divisors
$\val\bi-\val\bi'$ with $\bi,\bi'\in\cB_C(t)$, $t\ge\delta$,
allowing $C,t$ to vary. If their rank over $\Q$ is $j$, their
rank over $\mathbb F_\ell$ is also $j$. The corresponding ratios
$\rho_{C,\bi}/\rho_{C,\bi'}$ together with $E^+$ have rank $j+r$
modulo $\ell$th powers, both over $K$ and over any cyclotomic
extension $K(\zeta_D)$ containing $\zeta_\ell$.
\end{lemma}
\begin{proof}
The cofactors have norm $O_K(\log y/\log_2 y)$, so at most $O_K(\log y/(\log_2 y)^2)$
distinct prime ideals occur. Each row of the valuation matrix
has sum of absolute values $O_K(\log_2 y)$. By Hadamard's
inequality every minor has absolute value at most
\[
 \exp\left\{O_K\left(\frac{\log y\,\log(\log_2 y)}{(\log_2 y)^2}\right)\right\}
      =\exp(o(\log y))<\ell .
\]
A nonzero minor of order $j$ remains nonzero, and all larger
minors vanish. If $j=0$ the assertion is immediate.

An $\ell$th root in $K$ of a unit is itself a unit. Since
$E^+$ has finite index in the unit group, its free generators
remain independent modulo $\ell$th powers for all sufficiently
large $\ell$. Taking valuations now gives rank at least $j+r$.
Conversely, the group generated by the ratios and $E^+$ has
rank $j+r$, since the kernel of the divisor map on totally
positive elements is $E^+$. Its torsion has order prime to
$\ell$. This proves equality over $K$, and the nonabelian
argument of Section~\ref{sec:large} gives equality over the
cyclotomic field.
\end{proof}

\subsection{The distribution of power residues}\label{sec:model}
The main term in \eqref{eq:arerror} is the proportion of
automorphisms of the compositum over $K$ fixing $M$ pointwise.

\emph{The upper bound.}
For $D$ a set of primes in $(w,U]$ impose $\ell\mid q-1$ for
$\ell\in D$, leaving the other primes unrestricted. Since $K$
is unramified at the primes in $D$, inertia gives the full
cyclotomic degree. The proportion is therefore
\begin{equation}\label{eq:massD}
                     \prod_{\ell\in D}(\ell-1)^{-1}.
\end{equation}
Omit the indices with $\N\q_i\in D$. We may omit further
indices and prescribe at each of them a divisibility
$p'_i\mid I_\p(\beta_i)$ with $\beta_i$ as in \eqref{eq:reps},
$p'_i>U$ and $B'=\prod_i p'_i\le x^{3/8}$. Again the cyclotomic
degrees multiply by inertia, and the radical degree is $B'$
by Section~\ref{sec:large}. Thus \eqref{eq:massD} acquires the
factor \eqref{eq:extra}.

Write $D_c=D\cap(w,Z]$. For each $\ell\in D_c$ let $\pi_\ell$
be the set of multipliers $\rho_{C,\bi}\eta$,
$\bi\in\cB_C(\delta)$, $\eta\in\mathcal U$, which are $\ell$th
powers modulo $\p$. The tuple $\boldsymbol{\pi}=(\pi_\ell)_{\ell\in D_c}$
is determined by
\begin{equation}\label{eq:patternsize}
              O_K(\pi(Z)\log y/\log_2 y)=O_K(H/\log_2 y)
\end{equation}
power residue conditions, including those on units. Let $A_{i,\ell}$ be the
indicator that every multiplier available for $i$ belongs to
$\pi_\ell$. When $t_i<\delta$ we use only $1$, so $A_{i,\ell}=1$.

Let $L_0$ be obtained by adjoining to $K$ the roots of unity of
prime orders $\le w$, in $D$, or among the $p'_i$. Fix an
automorphism $\sigma$ of $L_0/K$ consistent with the prescribed
congruences. When $\sigma$ fixes $\zeta_\ell$, write $u_\ell(b)$
for the exponent of $\zeta_\ell$ in the Kummer quotient of $b$.
Then $\ell\mid I_\p(b)$ corresponds to $u_\ell(b)=0$.

For $\ell>w$, a product of multipliers which is an $\ell$th
power in $L_0$ is already an $\ell$th power in $K$
(Section~\ref{sec:large}). Hence for $\ell>w$ with
$\sigma(\zeta_\ell)=\zeta_\ell$ the characters of the group of
multiplier classes over $K$ occur equally often, independently
of $\sigma$. The radical degrees for distinct $\ell$ are coprime
over $L_0$. Thus the additional divisibilities above $U$ do
not affect the proportions at $D_c$.

Since $L_0/K$ is unramified at each retained $\q_i$,
\eqref{eq:marker} gives independence of the $\alpha_i$ modulo
the multipliers. For fixed values on the multipliers, the
$u_\ell(\alpha_i)$ are therefore independent and uniform.
For $\ell\in D_c$, requiring that neither $\alpha_i$ nor a fixed
alternative $\alpha_i\lambda$ be an $\ell$th power excludes
the values
\[
                     0,\qquad -u_\ell(\lambda).
\]
These coincide precisely when $\lambda\in\pi_\ell$. With one
fixed alternative per pair $(i,\ell)$, the proportions for
that pair thus depend only on $\pi_\ell$. Independence between
pairs persists when we specify only $\boldsymbol{\pi}$.

For $\ell\in D\setminus D_c$ or $\ell\le w$ use one representative
per index, chosen from the data at $D_c$. If $\ell\mid q-1$,
remove the representative when $\ell$ divides its index.
Otherwise $\ell\le w$, and we remove it independently with
probability $1/\ell$. This can only increase the probability
that none remain. For fixed $\sigma$ and fixed choices at $D_c$
the removals are independent with probabilities $1/\ell$, by
\eqref{eq:marker} in the first case and by construction in the
second. The same holds on averaging.

For fixed $\p$, the probability that a prime $\ell\le w$ removes
$b\ge1$ specified representatives $\beta_1,\ldots,\beta_b$
simultaneously is
\begin{equation}\label{eq:coins}
 \ind_{\ell\mid I_\p(\beta_j)\ (1\le j\le b)}
             +\ell^{-b}\ind_{\ell\nmid q-1}.
\end{equation}

\emph{The lower bound.}
Impose complete splitting in $F$ (Section~\ref{sec:lower}).
Since $F$ contains the required $\zeta_\ell$ and is unramified
at the $\q_i$, the conditions $\ell\mid I_\p(\alpha_i)$ are
independent, each of probability $1/\ell$, by \eqref{eq:marker}.

Write $\PP_0,\E_0$ for the proportion and mean over the
automorphisms satisfying the prescribed conditions. Both here
and in counting prime ideals we average also over the auxiliary
removals.

\begin{lemma}\label{lem:tests}
Let $\mathcal P$ specify either $(D,\boldsymbol{\pi})$ with possible
additional divisibilities as in \eqref{eq:extra}, or complete
splitting in $F$. The proportion $\omega$ of automorphisms
satisfying $\mathcal P$ is in the first case \eqref{eq:massD}
times the conditional probability of $\boldsymbol{\pi}$ and the
factor \eqref{eq:extra}, and in the second case $[F:K]^{-1}$.

For fixed $\mathcal P$ let $M$ be a product of $b$ removal
indicators at distinct pairs $(i,\ell)$ with $i$ retained.
Fix the representatives in advance, counting any further
required divisibilities among the $b$ factors. For $\ell\in D_c$
we also allow the indicator of the union of the conditions
for $\alpha_i$ and one alternative at $(i,\ell)$. Then, also for $b=0$,
\begin{equation}\label{eq:monomial}
 \Ex[\ind_{\mathcal P}M]=\omega\E_0 M+
 O\big(2^b\exp(O(H/\log_2 y))\,x^{-1/2}\logx^{10}\big).
\end{equation}
If $\omega=0$, the main term is understood to be zero.
\end{lemma}
\begin{proof}
On $\mathcal P$ the tests in a union coincide if the multiplier
lies in $\pi_\ell$ and are disjoint otherwise. At each $\ell\le w$
average the $m\ge1$ removals together. In \eqref{eq:coins} write
$\ind_{\ell\nmid q-1}=1-\ind_{\ell\mid q-1}$, giving an absolute
coefficient sum $1+2\ell^{-m}\le2$. These operations cost at
most $2^b$ in all and are unnecessary in the lower sieve.
Expanding the complements in $\boldsymbol{\pi}$ costs a further
$2^{O(H/\log_2 y)}$ by \eqref{eq:patternsize}. Apply
\eqref{eq:arerror} to each resulting splitting condition and
recombine the main terms in the Galois group, without dividing
by $\omega$.
\end{proof}

\subsection{Sieving the representatives}
In either sieve put $X_i=1$ if a representative for $\q_i$
remains, and $X_i=0$ otherwise.

\emph{Upper bound.} Put $T_i=\{\ell\in D_c:\ell\mid I_\p(\alpha_i)\}$.
Make a choice only in the two cases below.
\[
\begin{array}{c|c|c}
 T_i & \text{required divisibility} & \text{representative}\\ \hline
 \varnothing & \text{none} & \alpha_i\\
 \{\ell\},\ A_{i,\ell}=0 & \ell\mid I_\p(\alpha_i)
                          & \alpha_i\lambda_{i,\ell}
\end{array}
\]
In the second row take the first available $\lambda_{i,\ell}$
outside $\pi_\ell$ in a fixed order. Then
$\ell\nmid I_\p(\alpha_i\lambda_{i,\ell})$. For $X_i=1$ we
require a choice in the table, no divisor from $D$ in the
resulting index, and no removal at $\ell\le w$. For $t_i<\delta$
only the first row is available.

\emph{Lower bound.} Given splitting in $F$, use only $\alpha_i$.
For $X_i=1$ its index must have no prime divisor up to $w_i\le w$,
where $\log w_i\gg \log y$, and none in a specified subset of $(w,Z]$.
For all these primes $\zeta_\ell\in F$. Section~\ref{sec:commonindices}
specifies the sets and proves that $X_i=1$ whenever a relevant
multiple of $\q_i$ has a primitive generator.
\begin{lemma}\label{lem:transfer}
In either sieve take $\mathcal P$ as in Lemma~\ref{lem:tests},
with $\omega>0$. Let $I$ be any set of retained indices for
which no additional divisibilities are prescribed. Put
$p_i=\PP_0(X_i=1)$. For every fixed $A>0$,
\begin{equation}\label{eq:transfer}
 \Ex\left[\ind_{\mathcal P}\prod_{i\in I}(1-X_i)\right]
 =\omega\prod_{i\in I}(1-p_i)
 +O\left(\omega\ee^{-AY}+x^{-1/2+o(1)}\exp(C_A Y\log y)\right).
\end{equation}
The constant $C_A$ depends only on $A,K$ and a fixed lower
bound for $\log w_i/\log y$ in the lower sieve. In particular it is
independent of $\mathcal P$ and $\omega$.
\end{lemma}
\begin{proof}
Fix $J\subseteq I$ with $|J|=j$. In the upper sieve prescribe
each $T_i$ by a row of the table, specifying $\ell$ in the second.
Keep the multiplier $\lambda_i$ ($1$ in the first row) fixed
even when exclusions are dropped. Impose the divisibilities
$H_0$ in the middle column and set their pairs aside.
For $h\in D_c\setminus T_i$ require
$h\nmid I_\p(\alpha_i)$ to fix $T_i$ exactly and
$h\nmid I_\p(\alpha_i\lambda_i)$ to sieve the representative.
For $h\in D\setminus D_c$ or $h\le w$ sieve only the latter.

Fix the multiplier characters at $D_c$. The pairs are then independent.
Thus $\PP_0(H_0)=\prod_{i\in J}\prod_{h\in T_i}h^{-1}$.
At the remaining pairs the exclusion probabilities are
\[
 r_{i,h}=(2-\ind_{\lambda_i\in\pi_h})/h
    \quad(h\in D_c\setminus T_i),\qquad
 r_{i,h}=1/h\quad\text{elsewhere}.
\]
These probabilities depend only on $\boldsymbol{\pi}$, so averaging preserves independence.
In the lower sieve $H_0$ is vacuous and $r_{i,h}=1/h$.
The completed cases are disjoint, whence
\[
 \sum_{\rm cases}\PP_0(H_0)\prod_{i,h}(1-r_{i,h})
                      =\prod_{i\in J}p_i .
\]
The small primes give $p_i\le\sieveprod(w)$ or $p_i\le\sieveprod(w_i)$.
Thus $p_i\ll1/\log y$ and $\sum_{i\in I}p_i\le C_0Y$ by \eqref{eq:rowcounts}.
Take $h_0$ to be the least odd integer $\ge D_1Y$, with $D_1$
so large that $(\ee C_0/D_1)^{D_1}\le\ee^{-A-1}$.
For $1\le j\le h_0$ restrict the count to $\mathcal P$ and $H_0$.
Since $H_0$ involves at most $j$ pairs, Lemma~\ref{lem:tests}
allows us to apply Proposition~\ref{prop:square} with
\[
 \omega\PP_0(H_0),\qquad b=2,\qquad
 \Delta=2^j\exp(O(H/\log_2 y))x^{-1/2}\logx^{10} .
\]
Take $w_{i,h}=h$, $\alpha=1/\log U$, $s=2$ and cutoff
$\exp(D_2Y\log y)$. Since $r_{i,h}\le2/h$ and $h^\alpha-1\ll\alpha\log h$,
\[
 B\ll\frac{j}{\log U}\sum_{h\le U,\ h\ {\rm prime}}\frac{\log h}{h}
       \ll j,\qquad \sum_{i,h}h^{-2}\ll j .
\]
There are at most $j\pi(U)$ pairs. Hence
$\log\eta\le O(j)-D_2Y\log y/\log U$ and \eqref{eq:coef} gives
$\log\max_\pm\|P^\pm\|_2\le4D_2Y\log y+O(j+\log(2+jU))$.
Since $\log U\sim \log y$, choosing $D_2$ sufficiently large in terms
of $D_1,A$ gives $\eta\le1/2$ and
$4B\eta\le\ee^{-(A+C_0+1)Y}$.

There are at most $(1+\pi(Z))^j=\exp(O_A(Y\log y))$ cases. As the
completed cases are disjoint, this factor enters only the
absolute error. Summing \eqref{eq:squaretransfer} and using
\eqref{eq:monomial} for $j=0$, we obtain
\begin{equation}\label{eq:firsttransfer}
 \Ex\left[\ind_{\mathcal P}\prod_{i\in J}X_i\right]
 =\omega\prod_{i\in J}p_i\,\big(1+O(\ee^{-(A+C_0+1)Y})\big)
       +O\left(x^{-1/2+o(1)}\exp(O_A(Y\log y))\right).
\end{equation}
Apply Lemma~\ref{lem:outer} with $h=h_0$. The error proportional
to $\omega$ is
$\ll\omega\{(\ee C_0/D_1)^{h_0}+\ee^{-(A+1)Y}\}$, and there are
at most $2^k=\exp(O(Y\log y))$ absolute errors. This gives
\eqref{eq:transfer}.
\end{proof}

For $\omega=0$ use \eqref{eq:monomial} with $M=1$, taking the main term in \eqref{eq:transfer} to be zero.

\subsection{Removing the bound on prime divisors of the indices}

\begin{proposition}\label{prop:couple}
Fix $A>0$. For $c_*$ sufficiently small there exists $\eta>0$ such that
\begin{equation}\label{eq:couple}
 \Px(\cA_\xi)\le
 \exp(O(\log y))\sum_{D,\boldsymbol{\pi}}\omega(D,\boldsymbol{\pi})
                   \prod_{i\ \text{retained}}(1-p_i)
          +O(\ee^{-AY}+x^{-\eta}).
\end{equation}
Here $\omega(D,\boldsymbol{\pi})$ is the product of \eqref{eq:massD} and
the conditional probability of $\boldsymbol{\pi}$. The product over $i$ is
restricted to $\N\q_i\notin D$. If on the left we prescribe a
collection of possible pairs $(D,\boldsymbol{\pi})$, with $D$ the exact set
of prime divisors of $q-1$ in $(w,U]$, the sum on the right may
be restricted to the same collection.
\end{proposition}
\begin{proof}
First take $D$ to be exact and retain the indices with $\N\q_i\notin D$.
Apply Lemma~\ref{lem:large} to \eqref{eq:reps} with
$M=B_*$, $V=U$, $t=t_0=\lceil Y\rceil$. Here $B_*/U\ll\log_2 y/\log y$
and $(CB_*)^{t_0}=\exp(O(Y\log y))$ by \eqref{eq:rowcounts}.
Outside the exceptional set delete the at most four retained
indices in $\bigcup_{\ell>x^{1/3}}\mathcal J(\ell)$. For each
remaining index in $\mathcal J$ choose a representative with
a prime divisor $U<p'_i\le x^{1/3}$ of its index, and delete
these indices also. There are $j<t_0$ such deletions and
$B'=\prod p'_i<x^{1/24}$.

For $i$ in the remaining set $I$, the condition $X_i=1$ gives
a primitive root. Indeed, no prime above $U$ divides the index,
$D$ is exact, and the auxiliary removals only discard candidates.
Thus $\cA_\xi$ implies $X_i=0$ for every $i\in I$. For each
allowed $(D,\boldsymbol{\pi})$ and each choice of deletions we may now drop
the requirements $\ell\nmid q-1$ for $\ell\in(w,U]\setminus D$,
keeping $I$ and the sieve fixed. In \eqref{eq:transfer} the
additional divisibilities multiply $\omega(D,\boldsymbol{\pi})$ by
$1/(B'\varphi(\rad B'))$ without changing the $p_i$ on $I$.

Fix $D,\boldsymbol{\pi}$ and the omissions above $x^{1/3}$. Relative to the
weighted product before deletions, all choices of $j$ further
omissions contribute at most
\[
 \exp(O((j+4)/\log y))\,\frac{B_*^j}{j!}
          \sum_{p'_1,\ldots,p'_j>U}\frac1{B'\varphi(\rad B')}
       \ll \exp(O((j+4)/\log y))(B_*/U)^j .
\]
Indeed the missing factors cost at most $(1-C_K/\log y)^{-j-4}$
and the factorials in \eqref{eq:rowfactor} and \eqref{eq:sumseries}
cancel. Since $B_*/U=o(1)$ the sum over $j$ is bounded. The same
holds for the error proportional to $\omega$, and
\[
 \sum_{D,\boldsymbol{\pi}}\omega(D,\boldsymbol{\pi})
     =\prod_{w<\ell\le U}(1+1/(\ell-1))\ll1
\]
by \eqref{eq:reciprocal}. Use $A+1$ in \eqref{eq:transfer} to
absorb $(1+k)^4=\exp(O(\log y))$ into the error.

For the absolute errors there are
$2^{\pi(U)}=\exp(O(Y\log y))$ choices of $D$, at most $\exp(O(H/\log_2 y))$
choices of $\boldsymbol{\pi}$ by \eqref{eq:patternsize}, and at most
$x^{11/240}\zeta(11/10)^j$ prime tuples of product below $x^{1/24}$.
On summing over $j$, \eqref{eq:rowfactor} gives the factor
\[
 \sum_{j<t_0}\frac{(\zeta(11/10)B_*)^j}{j!}
          \le\exp(O(Y\log y)),
\]
since $t_0\ll Y$ and $\log(2+B_*)\ll\log y$. Also
$(B_*/U)^{t_0}\ll_A\ee^{-AY}$. Thus the remaining errors in
\eqref{eq:largeerror} and \eqref{eq:transfer} are together
\[
 \ll x^{-1/9+o(1)}+
 (x^{-7/80+o(1)}+x^{-1/96}+x^{-1/2+11/240+o(1)})\exp(O_A(Y\log y)).
\]
Choose $C=C(A,K)\ge1$ bounding the coefficients of $Y\log y$
here and in the lower sieve of
Lemma~\ref{lem:transfer} with $\log w_i\ge\tfrac12\log y$. For
$Cc_*\le1/384$ we have $\exp(CY\log y)\le x^{1/384}$, even at the
upper endpoint of \eqref{eq:range}. The combined error above and
the absolute error of the lower sieve are then $O(x^{-1/192})$.
Also $AY/\log x\le Ac_*/\log y=o(1)$.
\end{proof}

\section{Proof of the joint estimate}\label{sec:bounds}

Put $\theta=\sieveprod(w)$ and $B_0=k(\theta+\theta^2/2)$.
We prove
\[
 \log\Px(\cA_\xi)=-B_0+H\int_\epsilon^T\Psi(s)\dd s+O(\err).
\]
The maximum in \eqref{eq:psi} enters twice. It estimates the
sum over power residue conditions in the upper sieve and
determines the splitting field in the lower sieve.

\subsection{The common expansion of the two products}\label{sec:upper}
Write $R_D=\sum_{\ell\in D}1/\ell$. We shall use the same
expansion for the two sieves. Suppose that, apart from $m$
omitted indices,
\[
 p_i=\theta\left(1-\sum_{\ell\in D}a_{i,\ell}/\ell+O(R_D^2)\right)
                     +e_i,\qquad
 0\le p_i\ll 1/\log y,\quad \sum_i|e_i|\ll\err,
\]
where $0\le a_{i,\ell}\le1$, also at the omitted indices.
Then
\begin{equation}\label{eq:upperproduct}
 \log\prod_{i\ {\rm retained}}(1-p_i)
   =-B_0+\sum_{\ell\in D}\frac{\theta}{\ell}\sum_{i=1}^k a_{i,\ell}
            +O(\err+m/\log y).
\end{equation}
Indeed $\log(1-p_i)=-p_i-p_i^2/2+O(p_i^3)$. In the linear
term retain the double sum, and in the quadratic term use
$|p_i^2-\theta^2|\ll |p_i-\theta|/\log y$. Restoring the missing
indices in the main terms costs $O(m/\log y)$. The total error is
\[
 \ll m/\log y+\sum_i |e_i|+
 k(\theta R_D^2+\theta^2R_D+\theta^3)\ll m/\log y+\err
\]
by \eqref{eq:rowcounts} and \eqref{eq:reciprocal}.
By the prime number theorem with remainder,
$\sieveprod(t)=\ee^{-\gamma}/\log t+O_B((\log t)^{-B})$ for every fixed $B>0$.
Since $\log w=\log y-3\log_2 y+\log\epsilon$,
\[
 \theta=\frac{\ee^{-\gamma}}{\log y}
       +\frac{\ee^{-\gamma}(3\log_2 y-\log\epsilon)}{(\log y)^2}
       +O\left(\frac{(\log_2 y)^2}{(\log y)^3}\right).
\]
Substitution in \eqref{eq:pnt} gives
$k\theta^2/2=c\ee^{-\gamma}H/2+O(H\log_2 y/\log y)$ and
\begin{equation}\label{eq:baseline}
 B_0=cY+H\left(3c \log_2 y-c\log\epsilon+c_1+c\ee^{-\gamma}/2\right)+O(\err).
\end{equation}

\emph{The upper sieve.}
For $\ell\in D_c$ recall $A_{i,\ell}$ from Section~\ref{sec:model}.
Put $A_{i,\ell}=1$ for $\ell\in D$ above $Z$.
For every retained $i$,
\begin{equation}\label{eq:rescue}
 p_i=\theta\left(1-\sum_{\ell\in D}\frac{A_{i,\ell}}{\ell}
                   +O(R_D^2)\right).
\end{equation}
For $h\in D_c\setminus\{\ell\}$ the second row of the table
before Lemma~\ref{lem:transfer} excludes one or two values
according as $\lambda_{i,\ell}\in\pi_h$ or not. Summing the
two rows gives
\begin{equation}\label{eq:exactrescue}
\begin{aligned}
 \frac{p_i}{\theta}
 &=\prod_{h\in D}(1-1/h)\\
 &\quad+\prod_{h\in D\setminus D_c}(1-1/h)
   \sum_{\substack{\ell\in D_c\\ A_{i,\ell}=0}}\frac1\ell
    \prod_{\substack{h\in D_c\\h\ne\ell}}
    \left(1-\frac{2-\ind_{\lambda_{i,\ell}\in\pi_h}}{h}\right).
\end{aligned}
\end{equation}
The first row contributes $1-R_D+O(R_D^2)$ by the first two
Bonferroni bounds. Each term in the second contributes
$\ell^{-1}(1+O(R_D))$. Thus the linear terms cancel precisely
for those $\ell$ with $A_{i,\ell}=0$. This proves
\eqref{eq:rescue}. We can now apply \eqref{eq:upperproduct}
with $a_{i,\ell}=A_{i,\ell}$, $e_i=0$ and $m\le n|D|$.

\subsection{The local factors}
Fix $\ell\in D_c$. If some totally positive unit fails to be an
$\ell$th power modulo $\p$, some generator of $E^+$ fails and
$A_{i,\ell}=0$ whenever $t_i\ge\delta$. Otherwise let $V_\ell$
be the rational span of the divisors $\val(\bi\ai_C^{-1})$ with
$\bi\in\cB_C(\delta)$ and $\rho_{C,\bi}\in\pi_\ell$. Then
\[
 \rho_{C,\bi}\in\pi_\ell\quad\Longleftrightarrow\quad
        \val(\bi\ai_C^{-1})\in V_\ell
           \qquad(\bi\in\cB_C(\delta)).
\]
Only the reverse implication needs proof. Adjoining a divisor
already in the span leaves the rank unchanged. By
Lemma~\ref{lem:rank} the same holds for the classes of the
generators together with the units modulo $\ell$th powers.
Thus the new generator is an $\ell$th power modulo $\p$.
It follows that $A_{i,\ell}=A_{C,V_\ell}(t_i)$ for $t_i\ge\delta$,
even at omitted indices.

For $\ell\in D_c$ put $M_\ell=M_\delta(V_\ell)$ if
$\overline{E^+}\subset A_\p^\ell$ and $M_\ell=0$ otherwise.
Put $M_\ell=c$ for $\ell>Z$. Then uniformly in $D$ and $\boldsymbol{\pi}$,
\begin{equation}\label{eq:gain}
 \sum_{\ell\in D}\frac{\theta}{\ell}\sum_i A_{i,\ell}
     =(\log y)\sum_{\ell\in D}\frac{M_\ell}{\ell/H}+O(\err).
\end{equation}
Indeed in all cases
$\sum_i A_{i,\ell}=\ee^\gamma yM_\ell/\log y+O(y\delta/\log y)$ by \eqref{eq:pnt}.
The indices with $t_i<\delta$ account for at most $O(y\delta/\log y)$.
Now $\theta=(\ee^{-\gamma}/\log y)(1+O(\delta))$ and $Y=H\log y$. Thus summation
costs $O(Y\delta R_D)=O(\err)$ by \eqref{eq:reciprocal}.

\begin{lemma}\label{lem:prices}
With the weights $\omega(D,\boldsymbol{\pi})$ of Proposition~\ref{prop:couple}
and $M_\ell$ as above, for each fixed $C>0$ we have
\begin{equation}\label{eq:priceint}
 \log\sum_{D,\boldsymbol{\pi}}\omega(D,\boldsymbol{\pi})
  \exp\!\left(\frac{C|D|}{\log y}+(\log y)\sum_{\ell\in D}\frac{M_\ell}{\ell/H}\right)
   = H\int_\epsilon^T\Psi(s)\dd s+O_C(\err).
\end{equation}
\end{lemma}
\begin{proof}
The sum factors over $w<\ell\le U$ by Section~\ref{sec:model}.
For $s=\ell/H$, with $\E_\ell$ denoting expectation conditional
on $\ell\mid q-1$, the factor is
\[
 F_\ell=1+\frac{\ee^{C/\log y}}{\ell-1}\E_\ell\exp(M_\ell\log y/s).
\]
The $1$ leaves $\ell$ unrestricted. For $\ell>Z$ we have
$M_\ell=c$, whence
$0\le\sum_{Z<\ell\le U}\log F_\ell
\ll\exp(c\log y/T)\sum_{Z<\ell\le U}1/\ell=o(\err)$
since $c\le \ee^{-\gamma}<T/2$. We henceforth take $w<\ell\le Z$.

\emph{The rational calculation.}
Over $\Q$ put $J=\pi(\xi/\delta)$ and write $p_j$ for the
$j$th prime. If $p_j$ with $j\le J$ is the first $\ell$th
power nonresidue, then for $\delta\le t\le1$ all the cofactors
are powers precisely when $t>\xi/p_j$. By independence this
case, including the congruence, has weight
$\ell^{1-j}(1-1/\ell)/(\ell-1)=\ell^{-j}$. If all $J$ primes
are powers the weight is $\ell^{-J}/(\ell-1)=\sum_{j>J}\ell^{-j}$.
Thus, even for $J=0$,
\[
 F_\ell=1+\ee^{C/\log y}\sum_{j\ge1}\ell^{-j}
   \exp\!\left\{\frac{\ee^{-\gamma}\log y}{s}\big(1-\max\{\delta,\xi/p_j\}\big)\right\}.
\]
For $J\ge1$ and $\xi/p_J=\delta$ the last two cases give the same $M_\ell$.

\emph{Initial segments in the narrow classes.}
For each $C$ the sets $\cB_C(t)$ with $t\ge\delta$ are nested.
Choose one such set, possibly empty, in each class. Take the
span of the divisors $\val(\bi\ai_C^{-1})$ over all the chosen
sets. The family $\mathcal W$ of spans so obtained satisfies
\[
 |\mathcal W|\ll_K(1+1/\delta)^{\htop}.
\]
Indeed all the ideals in these sets have norm $O_K(1/\delta)$,
and ideals of equal norm enter together. For any $V$ choose in
each class the largest of these sets whose divisors
$\val(\bi\ai_C^{-1})$ all lie in $V$. Their span $V'$ belongs
to $\mathcal W$ and is contained in $V$. By nesting,
$A_{C,V'}(t)=A_{C,V}(t)$ for $t\ge\delta$, so
$M_\delta(V')=M_\delta(V)$.

For $V\in\mathcal W$ let $\mathcal R_\ell(V)$ require that the units in
$E^+$ and all $\rho_{C,\bi}$ with $\bi\in\cB_C(\delta)$ and
$\val(\bi\ai_C^{-1})\in V$ be $\ell$th powers. The divisors
in this condition span exactly $V$. Hence by Lemma~\ref{lem:rank}
and Section~\ref{sec:model},
\[
 \PP_\ell(\mathcal R_\ell(V))=\ell^{-r-\dim V},\qquad
 M_\ell=\max_{\substack{V\in\mathcal W\\\mathcal R_\ell(V)\ {\rm holds}}}
                      M_\delta(V),
\]
where $\PP_\ell$ corresponds to $\E_\ell$ and an empty maximum
is zero. Indeed, $\mathcal R_\ell(V)$ implies $V\subseteq V_\ell$
and hence $M_\delta(V)\le M_\ell$. Conversely, when the units
pass, apply the preceding construction to $V_\ell$. The
resulting $V'$ satisfies $\mathcal R_\ell(V')$ and gives equality.

Put
\[
 T_\ell=\max_{V\in\mathcal W}
     \left(\frac{M_\delta(V)\log y}s-(d+\dim V)\log\ell\right)_+ .
\]
For the lower bound keep $1$ if $T_\ell=0$ and otherwise one
maximising event, since $\ee^{C/\log y}\ell/(\ell-1)\ge1$.
For the upper bound sum over the events, which may overlap,
allowing $1$ if the units fail. As $d=1+r$, we have
$\ell^{-r-\dim V}\exp(M_\delta(V)\log y/s)\le\ell\ee^{T_\ell}$ and hence
\[
 \ee^{T_\ell}\le F_\ell\le
  1+\frac{\ee^{C/\log y}}{\ell-1}
        \left(1+\ell|\mathcal W|\ee^{T_\ell}\right).
\]
Since $\log|\mathcal W|\ll_K\log_2 y$, we obtain
\[
 \log F_\ell=T_\ell+O_C(\log_2 y)
            =\Psi(s)\log y+O_C\big((1+1/s)\log_2 y\big).
\]
For the second equality, the passage from $V$ to $V'\subseteq V$
shows that admitting all finite dimensional $V$ leaves $T_\ell$
unchanged. In either maximum a positive term requires
$d+\dim V\ll1/s$, since $M_\delta\le M\le c$ and
$\log\ell=\log y+O(\log_2 y)$. On these spaces replacing $M_\delta$ by $M$
and $\log\ell$ by $\log y$ costs $O(\log_2 y/s)$, as
$0\le M-M_\delta\le \ee^{-\gamma}\delta$ and $\delta\log y=\log_2 y$. Both maxima
include zero.

\emph{Summation.} By \eqref{eq:reciprocal} the total error is
\[
 \ll_C (\log_2 y)\left(\pi(Z)+H\sum_{w<\ell\le Z}1/\ell\right)
       \ll_C H(\log_2 y)^2/\log y=\err .
\]

For the main term we use
\begin{equation}\label{eq:riemann}
 (\log y)\sum_{w<\ell\le Z}\Psi(\ell/H)
     =H\int_\epsilon^T\Psi(s)\dd s+O(\err).
\end{equation}
In fact partial summation and the prime number theorem give the
integral with a factor $\log y/\log(sH)=1+O(\log_2 y/\log y)$. Since $\Psi$ is
nonincreasing and $\Psi(\epsilon)\le c/\epsilon=O((\log y)^2)$, the
prime number theorem remainder, using
$\pi(v)-\Li(v)\ll v/\log^7 v$ for $w\le v\le Z$, is
$O(Z\Psi(\epsilon)/(\log y)^6)=O(H/(\log y)^4)$, independently of the
number of changes of slope. Removing the factor
introduces an error $O(\err)$ since $\int_\epsilon^T\Psi(s)\dd s\ll\log_2 y$.
\end{proof}

By \eqref{eq:upperproduct}, \eqref{eq:gain} and
Lemma~\ref{lem:prices}, the first term on the right of
\eqref{eq:couple} is at most
$\exp\{-B_0+H\int_\epsilon^T\Psi(s)\dd s+O(\err)\}$.
On inserting \eqref{eq:baseline}, the terms involving the
cutoff combine to give
\[
 H\left(c\log\epsilon+\int_\epsilon^T\Psi(s)\dd s\right)
 =-cH(1-\log c+\cH)+O(H/\log y)
\]
by Lemma~\ref{lem:entropy}. Thus
\begin{equation}\label{eq:upperfinal}
 \log\Px(\cA_\xi)\le
 -cY-H[3c \log_2 y+c_1+c\ee^{-\gamma}/2+c(1-\log c+\cH)]+O(\err).
\end{equation}
Indeed, fix $A>\ee^{-\gamma}$ in Proposition~\ref{prop:couple}. Since
$c\le \ee^{-\gamma}$ and $Y=o(\log x)$, both additive errors in
\eqref{eq:couple} are negligible compared with the asserted bound.

\subsection{A splitting field for the lower bound}\label{sec:lower}
Put $D_*=\{\ell:w<\ell\le Z,\ T_\ell>0\}$ and for each
$\ell\in D_*$ choose $V_\ell^*\in\mathcal W$ attaining $T_\ell$.
By Lemma~\ref{lem:prices} and \eqref{eq:riemann},
\begin{equation}\label{eq:trim}
 \sum_{\ell\in D_*} T_\ell
     = H\int_\epsilon^T\Psi(s)\dd s+O(\err).
\end{equation}
Begin with $F_0$ of \eqref{eq:basicfield}. For $\ell\in D_*$
adjoin $\zeta_\ell$ and the roots required by $\mathcal R_\ell(V_\ell^*)$.
By Lemma~\ref{lem:rank} this costs at most
$(d+\dim V_\ell^*)\log\ell$ in the logarithm of the degree.
For $u=H/(\log y)^4<\ell\le w$ adjoin $\zeta_\ell$, the $\ell$th roots
of generators of $E^+$ and those of the $\rho_{C,\bi}$ with
$\N\bi\le\sqrt{H/\ell}\le (\log y)^2$. This last range costs
\begin{equation}\label{eq:smallcost}
       \ll\sum_{\ell\le w}(1+\sqrt{H/\ell})\log\ell
          \ll w+\sqrt{Hw}\ll H/\log y .
\end{equation}
The resulting field $F$ is Galois over $K$ and unramified
outside $S$ at finite places, since all the radicands are
$S$-units and the exponents are supported on primes up to $Z$.
In particular $F/K$ is unramified at the $\q_i$.
By submultiplicativity of degrees,
\begin{equation}\label{eq:cost}
 \log[F:K]\le\sum_{\ell\in D_*}(d+\dim V_\ell^*)\log\ell
            +O(H/\log y)\ll H(1+\log_2 y),
\end{equation}
using $d+\dim V_\ell^*\ll H/\ell$ and \eqref{eq:reciprocal}.

\subsection{Common divisors of the residual indices}\label{sec:commonindices}
Suppose $\p$ splits completely in $F$. Every totally positive
generator of an ideal supported on $S$ is then a square modulo
$\p$ and fails to be primitive, since $q$ is odd.
Every remaining relevant ideal has the form $\q_i\bi$ with
$t_i\N\bi\le1$. Put
\begin{equation}\label{eq:rowcut}
 w_i=\max\{u,\min(w,Ht_i^2)\},\qquad
 \theta_i=\sieveprod(w_i).
\end{equation}
We have $\tfrac12\log y\le\log w_i=\log y+O(\log_2 y)$. For $\ell\le u$ the field
$F_0$ supplies all the required roots. For $u<\ell\le w_i$ we
have $\N\bi\le 1/t_i\le\sqrt{H/\ell}$, so the construction of
$F$ again makes every $\rho_{C,\bi}$ in question and every
totally positive unit an $\ell$th power modulo $\p$. Hence
$\ell\mid I_\p(\alpha_i)$ implies the same divisibility for
every totally positive generator of every relevant multiple of
$\q_i$. The total error in lowering the cutoff to $w_i$ is
\begin{equation}\label{eq:thetaerr}
              \sum_i|\theta_i-\theta|\ll H/\log y .
\end{equation}
Indeed $N(t)=\#\{i:t_i\le t\}\ll_K yt/\log y$ for $t\ge Z/y$
and is zero otherwise. A prime $u<\ell\le w$ is omitted only if
$t_i<\sqrt{\ell/H}$. Also
$\theta_i-\theta\le\theta_i\sum_{w_i<\ell\le w}1/\ell$
and $\theta_i\ll1/\log y$. Summing first over the omitted primes gives
\[
 0\le\sum_i(\theta_i-\theta)
 \ll\frac1{\log y}\sum_{u<\ell\le w}\frac{N(\sqrt{\ell/H})}{\ell}
 \ll_K \frac{Y}{\sqrt H}\frac{\sqrt w}{\log w}\ll H/\log y,
\]
by partial summation over the primes.

For $\q_i$ use the primes $\ell\le w_i$ and the primes
$\ell\in D_*$ for which $t_i\ge\delta$ and $A_{i,V_\ell^*}=1$.
In the latter case every relevant ratio has divisor in
$V_\ell^*$ and is an $\ell$th power modulo $\p$ by construction.
Thus if $X_i=0$, a single prime divides the indices of all
totally positive generators of all relevant multiples of $\q_i$.
By the decomposition preceding \eqref{eq:pnt}, this accounts
for every relevant ideal. We have proved
\[
 \{\p\text{ splits completely in }F\}
       \cap\bigcap_{i=1}^k\{X_i=0\}\ \subseteq\ \cA_\xi .
\]
In this sieve the probabilities of Lemma~\ref{lem:transfer} are
\[
 p_i=\theta_i\prod_{\ell\in D_*}
       \left(1-\frac{\ind_{t_i\ge\delta}A_{i,V_\ell^*}}{\ell}\right).
\]
In \eqref{eq:upperproduct} take $D=D_*$, $m=0$ and
$a_{i,\ell}=\ind_{t_i\ge\delta}A_{i,V_\ell^*}$. By
\eqref{eq:thetaerr} replacing $\theta_i$ by $\theta$ costs
$O(H/\log y)$ in all. The product then has quadratic error
$O(\theta R_{D_*}^2)$ per index. By \eqref{eq:pnt} and the expansion of $\theta$,
\[
 \frac{\theta}{\ell}\sum_i a_{i,\ell}
   =\frac{Y}{\ell}\big(M_\delta(V_\ell^*)+O(\delta)\big)
                                 \qquad(\ell\in D_*).
\]
The errors sum to $O(Y\delta R_{D_*})=O(\err)$ by \eqref{eq:reciprocal}.
Since $Y=H\log y$, subtracting the upper bound \eqref{eq:cost}
for $\log[F:K]$ leaves $T_\ell$ at each $\ell\in D_*$,
with a further error $O(H/\log y)$. Thus by \eqref{eq:trim},
\begin{align}
 \log\frac{\prod_i(1-p_i)}{[F:K]}
 &\ge -B_0+\sum_{\ell\in D_*}T_\ell-O(\err)\notag\\
 &=-B_0+H\int_\epsilon^T\Psi(s)\dd s-O(\err).
 \label{eq:lowerprod}
\end{align}
By Lemma~\ref{lem:transfer}, with $c_*$ sufficiently small,
\[
 \Px(\cA_\xi)\ge
 \frac{1}{[F:K]}\left\{\prod_i(1-p_i)-O(\ee^{-AY})\right\}
                  -O(x^{-\eta}).
\]
Since $p_i\le\theta_i\ll1/\log y$ and $k\ll y/\log y$, we have
$-\sum_i\log(1-p_i)\le2\sum_i p_i\le C_1Y$ for some $C_1=C_1(K)$.
Choose $A>1+\max(C_1,\ee^{-\gamma})$ for both sieves and then $c_*$ as at
the end of Section~\ref{sec:sieve}. As $\log[F:K]=o(Y)$ and
$Y=o(\log x)$, the errors relative to the main term are
$O(\ee^{-(A-C_1)Y}+x^{-\eta}\ee^{C_1Y+o(Y)})=o(1)$.
We may therefore take logarithms. Equations \eqref{eq:lowerprod},
\eqref{eq:baseline} and \eqref{eq:entropyid} give the reverse
of \eqref{eq:upperfinal}. All estimates are uniform in $\xi$,
since $c\ge\lambda_G$, $c-C_j\ll_K1/j$ and the cofactor sets
are contained in those for $\xi=1$. This proves
Theorem~\ref{th:tail}. \qed

This extends \eqref{eq:tailbound} to $y_0\le y\le\log x$ for
large enough $y_0$. The argument in Section~\ref{sec:limits}
now gives \eqref{eq:tail} for $\nu$, completing Theorem~\ref{th:mom}.

\subsection{Prime divisors of \texorpdfstring{$q-1$}{the group order} and of the unit index}
The first slope $\tau_1=\max_{j\ge1}C_j/j$ gives a common
threshold for the two sets of prime divisors.

\begin{corollary}\label{cor:boundary}
Assume \eqref{eq:D} and \eqref{eq:range}. Fix $0\le\xi\le1$,
$0<b_0<b_1$ and $\eta>0$. Given $\cA_\xi$, except on a set of
conditional probability $O(\exp(-\eta' H))$ for some $\eta'>0$, at most
$\eta H/\log y$ primes in $(b_0H,b_1H]$ fail to satisfy
\[
   \ind_{\ell\mid q-1}=\ind_{\ell\mid m_\p}=\ind_{\ell<\tau_1H}.
\]
Over $\Q$, $\tau_1=\ee^{-\gamma}(1-\xi/2)$. Thus the proportion of primes in
$(\ee^{-\gamma}H/2,\ee^{-\gamma}H]$ dividing $p-1$ tends in probability to one given
$G>y$ and to zero given $g>y$.
\end{corollary}
\begin{proof}
Keep $T$ as in \eqref{eq:cut} and write $s=\ell/H$.
For large $y$ the interval in question lies in $(w,U]$,
since $b_0,b_1$ are fixed. By the prime number
theorem we may choose $\epsilon_0>0$ so that
$|s-\tau_1|<\epsilon_0$ for fewer than $\eta H/(2\log y)$ primes.
For $s\le\tau_1-\epsilon_0$ an exception requires $\ell\nmid m_\p$.
Its local factor in Lemma~\ref{lem:prices} is at most $1+O(1/\ell)$,
while $\Psi(s)\ge\tau_1/s-1$ is bounded away from zero.
For $s\ge\tau_1+\epsilon_0$ an exception requires $\ell\mid q-1$.
If $s\le T$, failure of the unit condition contributes $O(1/\ell)$.
Otherwise sum over $\mathcal R_\ell(V)$. For $j=d+\dim V$,
$M_\delta(V)/s-j\le C_j/s-j\le-j(1-\tau_1/s)$.
Each term is therefore $\ll\exp(-c_0j\log y)$ for some $c_0>0$,
and $|\mathcal W|=\exp(O_K(\log_2 y))$. If $s>T$ the whole
contribution with $\ell\in D$ is
$\exp(C/\log y+c\log y/s)/(\ell-1)\ll y^{-1/3}$, since $c/T<1/2$.
This argument leaves $c_*$ independent of $b_0,b_1,\eta$.

The restrictions just used are determined by $(D,\boldsymbol{\pi})$.
Indeed below $Z$ membership of each of the unit generators in
$\pi_\ell$ decides the unit condition when $\ell\in D$.
Above $Z$ only $\ell\in D$ is required, since $T>\tau_1$.
Thus each prescribed exception outside the omitted interval
reduces the logarithmic upper bound by $\gg \log y$. If there are
more than $\eta H/\log y$ exceptions, at least $\eta H/(2\log y)$ give
this saving. Apply the restricted form of Proposition~\ref{prop:couple}
and sum over at most $\exp(O(H/\log y))$ choices of primes.
Comparison with \eqref{eq:tail} gives the result since $\err=o(H)$.
For $\Q$ the formula for $\tau_1$ follows from Lemma~\ref{lem:classone}.
\end{proof}

\section{The distribution of \texorpdfstring{$g$}{g} for primes with \texorpdfstring{$G>y$}{G greater than y}}\label{sec:two}

We work first with $\PP_\infty$, retaining $D_y$ as in
\eqref{eq:augmented}. For fixed $y$ we may also record all
primitive roots up to $y$ by truncating the prime divisors of
the indices and then applying \eqref{eq:restore}.
We need \eqref{eq:shortx} only on returning to $\Px$. Here
$q$ is a rational prime. We omit $p=2$.

\subsection{Quadratic characters and odd powers}
Let $\mathcal P$ be the set of $k=\pi(y)-1$ odd primes up to $y$.
Recall $b=p\bmod8$ and $z,R$ from \eqref{eq:zyn}. Write
\begin{equation}\label{eq:actweight}
 \begin{aligned}
 D&=\{q\in\mathcal P:q\mid p-1\},&
 w_D&=\prod_{q\in D}\frac1{q-1}
             \prod_{q\in\mathcal P\setminus D}\frac{q-2}{q-1},\\
 \beta_q&=-\log(1-1/q),&
 s_D&=\sum_{q\in D}\beta_q,\qquad
 \theta_D=\tfrac12\ee^{-s_D}.
 \end{aligned}
\end{equation}
For fixed $y$ the prime number theorem in arithmetic progressions
modulo $8\prod_{q\in\mathcal P}q$ gives density $w_D/4$ for
each $(b,D)$ with $b$ odd. This is the usual weight for the
prime divisors of $p-1$ (Ford \cite[(1.2)]{Ford}).

Given $(b,D)$, the symbols $(q/p)$ are independent by the
Chinese remainder theorem. For $q\in\mathcal P\setminus D$ the
$q-2$ classes $p\not\equiv0,1\bmod q$ occur equally often.
By quadratic reciprocity the proportion with $(q/p)=-1$ is
\begin{equation}\label{eq:signs}
 \tfrac12\left(1+\frac{\chi_b(q)}{q-2}\right),\qquad
 \chi_b(q)=(-1)^{(b-1)(q-1)/4},
\end{equation}
and $(q/p)=\chi_b(q)$ for $q\in D$.

For $\ell\in D$ and primes $q\le y$, including $2$, take
independent uniform residues $X_\ell(q)\bmod\ell$, independent
also of the quadratic symbols. Put
$X_\ell(n)=\sum_{q\mid n}v_q(n)X_\ell(q)$. Given $(b,D)$, we
may replace any simultaneous conditions that $n\le y$ be an
$\ell$th power by the congruences $X_\ell(n)=0$.

Indeed fix an admissible class modulo $8\prod_{q\in\mathcal P}q$.
For each $\ell$ let $j_\ell$ be the rank modulo $\ell$ of the
corresponding exponent vectors, including the column at $2$.
Over the corresponding cyclotomic field the primes
up to $y$ remain independent modulo odd $\ell$th powers by
Section~\ref{sec:large}. Thus the radical degrees are
$\ell^{j_\ell}$ and multiply. The specified automorphism fixes
$\zeta_\ell$ for $\ell\in D$. Counting its lifts as in
Section~\ref{sec:model} gives $\prod_{\ell\in D}\ell^{-j_\ell}$,
independently of the class. Vanishing is invariant under
conjugation, so Chebotarev gives the same probability for
primes. For any additional exponents $\ell>y$ the argument is
unchanged on adjoining their roots of unity, with the further
factor $1/(\ell-1)$ for each distinct $\ell\mid p-1$ required.

Let $\mathcal S$ consist of the integers $1\le n\le y$ with
$(n/p)=-1$ and $X_\ell(n)\ne0$ for every $\ell\in D$. These are
the integers whose residual indices have no prime divisor $\le y$.
When $b=1,5$, every $q\in D$ is a quadratic residue. Hence by
\eqref{eq:signs} the probability that $\mathcal S$ contains no
odd prime is
\begin{equation}\label{eq:trueavoid}
 B_D=\prod_{q\notin D,\ q\in\mathcal P}
                \left(1-\theta_D\frac{q-1}{q-2}\right).
\end{equation}
Independently, the probability that $2\notin\mathcal S$ is one
for $b=1$ and $1-2\theta_D$ for $b=5$. We shall compare $w_DB_D$
with the simpler weights
\begin{equation}\label{eq:weights}
 W_D=w_D(1-\theta_D)^{k-|D|},\qquad S=\sum_D W_D.
\end{equation}

Let $\mathcal C_y$ be the event that $D$ contains every odd
prime up to $2z/5$. On $\mathcal C_y$, comparison with the
Mertens products up to $y$ and $2z/5$ gives $\theta_D\asymp1/R$.
Dividing each factor in \eqref{eq:trueavoid} by $1-\theta_D$
leaves $1-\theta_D/((1-\theta_D)(q-2))$. Hence
\begin{equation}\label{eq:smallpert}
 B_D=(1-\theta_D)^{k-|D|}
                    \big(1+O((\log R)/R^2)\big),
\end{equation}
since $\sum_{2z/5<q\le y}1/q\ll(\log R)/R$. For any odd $b$
the conditional probability that $\mathcal S$ contains no prime
in $\mathcal P\setminus D$ is at most $(1-\theta_D)^{k-|D|}$ times
\[
 C_D=\prod_{q\in\mathcal P\setminus D}\left(1+\frac1{q-2}\right).
\]
Since $\theta_D/(1-\theta_D)\le1$, this follows factor by
factor from \eqref{eq:signs}. Mertens' formula gives $C_D\ll1$
on $\mathcal C_y$ and $C_D\ll \log y$ in general.
For $b=3,7$ on $\mathcal C_y$, the $\gg z/R$ primes $q\le2z/5$
with $q\equiv3\bmod4$ are nonresidues. Excluding them from
$\mathcal S$ gives a further factor $\le\exp(-cz/R^2)$ for some
$c>0$.

\subsection{Prime divisors exceeding \texorpdfstring{$y$}{y}}
Write $\mathcal N$ for the condition that $\mathcal S$ contain
no prime and $\mathcal T$ for the primitive roots up to $2z$.
Since $2z<y$ for large $y$, $\mathcal T\subseteq\mathcal S$ and
$\mathcal N\subseteq\{G>y\}$. Fix $(b,D)$.

Suppose first that $\mathcal S$ contains $j\ge1$ primes.
Specify these primes, possibly including $2$.
By \eqref{eq:signs} the probability of excluding the remaining
primes in $\mathcal P\setminus D$ is at most
$C_D(1-\theta_D)^{k-|D|}2^j$, since $(1-\theta_D)^{-1}\le2$.
If $G>y$, each of the $j$ indices has a prime divisor $\ell>y$.
A common divisor $\ell$ required at $m$ primes gives a factor
$1/((\ell-1)\ell^m)$ independently of the conditions at smaller
exponents $\le y$, since the $m$ exponent vectors are independent.
Summing over choices of divisors gives $\E S_0^j$ in
\eqref{eq:repeat} with $V=y$.
After division by $C_D(1-\theta_D)^{k-|D|}$ our bound is
\[
 \sum_{j=1}^{k+1}\binom{k+1}j 2^j\E S_0^j
    \le \E\big(\exp(2(k+1)S_0)-1\big)\ll R^{-2}.
\]
Indeed $s=2(k+1)\ll y/\log y$ gives
$\log\E\ee^{sS_0}\le\sum_{\ell>y}(\ee^{s/\ell}-1)/(\ell-1)
\ll s\sum_{\ell>y}\ell^{-2}\ll s/(y\log y)$ by partial summation.

Now suppose $\mathcal N$ holds and fix the residues for exponents
up to $y$. Each $n\in\mathcal S\cap[1,2z]$ has a valuation
strictly between zero and $y$, so $X_\ell(n)$ is uniform for
$\ell>y$. The probability that any such $n$ fails to be primitive
is at most
\[
 2z\sum_{\ell>y}\frac1{\ell(\ell-1)}
             \ll z/(y\log y)\ll R^{-4}.
\]
Averaging restores the factor
$\PP_\infty(\mathcal N\mid b,D)\le C_D(1-\theta_D)^{k-|D|}$.
Combining the two cases and summing over $(b,D)$ gives
\begin{equation}\label{eq:abscost}
 \PP_\infty(G>y,\ \mathcal N^c)
  +\PP_\infty(\mathcal N,\ \mathcal T\ne\mathcal S\cap[1,2z])
        \ll R^{-2}\sum_D C_D W_D .
\end{equation}

\subsection{Weights for the prime divisors of \texorpdfstring{$p-1$}{p minus one}}
Put $n=|D|$, $s=s_D$ and $f(s)=\log(1-\ee^{-s}/2)$.
In $\log(W_D/w_D)=(k-n)f(s)$ retain first the linear approximation
\[
 (k-n)f(s_*)+(k-n_*)f'(s_*)(s-s_*).
\]
Since $n,s$ are sums over $D$, exponentiation gives a product.
We choose $n_*,s_*$ to be the corresponding means of $n,s$.

\begin{lemma}\label{lem:prodmodel}
For all sufficiently large $y$ there is a unique pair
$A_*>0$, $0<\theta_*<1/2$ satisfying
\begin{equation}\label{eq:self}
 \begin{aligned}
 \rho_q&=\frac{\exp(A_*\beta_q)}
     {(q-2)(1-\theta_*)+\exp(A_*\beta_q)},&
 n_*&=\sum_{q\in\mathcal P}\rho_q,\quad
 s_*=\sum_{q\in\mathcal P}\beta_q\rho_q,\\
 \theta_*&=\tfrac12\exp(-s_*),&
 A_*&=\frac{(k-n_*)\theta_*}{1-\theta_*}.
 \end{aligned}
\end{equation}
Let $\PP_*$ be the law under which the events $q\in D$ are
independent with probabilities $\rho_q$. Put $\sigma_D=s_D-s_*$ and
\begin{equation}\label{eq:product}
 \mathcal Z=(1-\theta_*)^k\exp(-A_*s_*)
   \prod_{q\in\mathcal P}
   \left(\frac{q-2}{q-1}+\frac{\exp(A_*\beta_q)}{(q-1)(1-\theta_*)}\right).
\end{equation}
Then $A_*=zR+O(z/R)$, $\theta_*=\ee^{-\gamma}/R+O(R^{-3})$ and
$\E_*\sigma_D^2=(1+O(R^{-1}))/(zR^2)$. Uniformly for $0\le H_D\le1$,
\begin{equation}\label{eq:linweight}
 \frac1{\mathcal Z}\sum_D W_D H_D
   =\E_* H_D-\frac{A_*}{2(1-\theta_*)}\E_*(H_D\sigma_D^2)
                +O(R^{-2}).
\end{equation}
The second term on the right is $O(R^{-1}\sqrt{\E_*H_D})$.
Moreover $\mathcal Z^{-1}\sum_{D\notin\mathcal C_y}W_D\ll R^{-5}$.
\end{lemma}
\begin{proof}
\emph{The parameters.} For fixed $A_*\ge0$ the right side of
the equation for $\theta_*$ is continuous and decreasing in
$\theta_*$ and lies in $(0,1/2)$. The unique solution decreases
continuously as $A_*$ increases. Each term
\[
 (1-\rho_q)\frac{\theta_*}{1-\theta_*}
  =\frac{(q-2)\theta_*}{(q-2)(1-\theta_*)+\exp(A_*\beta_q)}
\]
decreases with $A_*$. Their sum decreases from a positive value
to zero, proving existence and uniqueness.

For $zR/2\le A_*\le2zR$ solve only the equation for $\theta_*$
and define $u$ by $u\log u=A_*$. Then $u\asymp z$, and
uniformly in this range, for $0\le j\le4$,
\begin{equation}\label{eq:logistic}
 \sum_{q\in\mathcal P}\beta_q^j
       |\rho_q-\ind_{q\le u}|\ll u^{1-j}/R^2 .
\end{equation}
Indeed $1-\rho_q\le q\exp(-A_*/q)\ll u^{-7}$ for $q\le u/8$,
and $\rho_q\ll\sqrt u/q$ for $q\ge2u$ since
$\beta_q=1/q+O(q^{-2})$. The latter range contributes
$O(u^{1/2-j}\log y)$, which suffices for all $j$.
In the intervening range put $v=(q/u-1)\log u$.
Here $\log((1-\rho_q)/\rho_q)=v/(1+v/\log u)+O(1)$,
uniformly for $0<\theta_*<1/2$. Hence
$|\rho_q-\ind_{q\le u}|\ll\exp(-|v|/2)$.
Each unit interval in $v$ contains $O(u/R^2)$ primes, by the
prime number theorem with error $O(u/\log^3u)$. Summing proves
\eqref{eq:logistic}. In particular
\[
  s_*=\sum_{3\le q\le u}\beta_q+O(R^{-2}),\qquad
  n_*=\pi(u)-1+O(u/R^2).
\]
Mertens' formula, with the factor at $2$ restored by $1/2$,
gives $\theta_*=(\ee^{-\gamma}/\log u)(1+O(R^{-2}))$, and
$n_*/k\ll R^{-3}$.

At either endpoint the right side of the equation for $A_*$
is asymptotic to $zR$. The solution therefore lies in this
range and satisfies $u\log u\,(\log u-\ee^{-\gamma})=\ee^{-\gamma}k(1+O(R^{-2}))$.
For $u\asymp z$ the derivative of the left side is $\asymp R^2$.
Comparison with \eqref{eq:zyn} gives $u=z+O(z/R^2)$. Hence
$A_*=zR+O(z/R)$, $\log u=R+O(R^{-2})$ and
$\theta_*=\ee^{-\gamma}/R+O(R^{-3})$.

\emph{The variance.} Put $U=\log u$ and $h(v)=\ee^v/(1+\ee^v)^2$.
For $u/8<q<2u$, \eqref{eq:self} gives
\[
 w_q=\log\frac{1-\rho_q}{\rho_q}
     =\frac{v}{1+v/U}+\log(1+v/U)+O(U^{-1}).
\]
Thus $w_q-v=O((1+v^2)/U)$, and every point between $v$ and $w_q$
has absolute value at least $|v|/2-O(1)$. Since $|h'|\le h$ and
$u^2\beta_q^2=1+O((1+|v|)/U)$,
\[
 u^2\beta_q^2\rho_q(1-\rho_q)
   =h(v)+O\big((1+v^2)\exp(-|v|/3)/U\big).
\]
Summation over unit intervals gives a total error $O(u/U^3)$.
As $\int_\R h(v)\dd v=1$, $\int_\R|h'(v)|\dd v\le1$ and $h$
decreases exponentially at either end, partial summation with
$\pi(t)-\Li(t)\ll t/\log^4t$ gives
\[
 \sum_{u/8<q<2u}h(v)
 =\frac{u}{U}\int_{-7U/8}^{U}
       \frac{h(v)}{U+\log(1+v/U)}\dd v+O(u/U^3)
 =\frac{u}{U^2}+O(u/U^3).
\]
The ranges $q\le u/8$ and $q\ge2u$ contribute respectively
$O(u^{-7})$ and $O(u^{-3/2})$ to
$\E_*\sigma_D^2=\sum_q\beta_q^2\rho_q(1-\rho_q)$ by the bounds
used for \eqref{eq:logistic}. Division of the central sum by
$u^2$ proves the variance estimate. We also have
\[
 \PP_*(\mathcal C_y^c)\le\sum_{q\le2z/5}q\exp(-A_*/q)\ll z^{-1/2}.
\]

\emph{The exceptional set.}
Let $N=|D|-n_*$. Independence and \eqref{eq:logistic} give
\begin{equation}\label{eq:fourth}
 \E_* N^4\ll z^2/R^4,\qquad \E_*\sigma_D^4\ll z^{-2}/R^4 .
\end{equation}
Indeed the fourth moment of a sum of independent centred
variables is at most the sum of their fourth moments plus three
times the squared variance. For a centred indicator both
moments of orders two and four are at most
$|\rho_q-\ind_{q\le u}|$. Use \eqref{eq:logistic} with $j=0,2,4$.

To transfer these bounds to the original weights, put
$K_D=W_D/(\mathcal Z\,\PP_*(D))$. By \eqref{eq:product},
\[
 K_D=\exp(\Delta_D),\qquad
 \Delta_D=(k-|D|)(f(s_D)-f(s_*))-A_*\sigma_D .
\]
We first prove $\E_*K_D^2\ll1$. Put
$B=k-n+A_*$ and $v=A_*/B$, where $n=|D|$. Then
\[
 \frac{\Delta_D}{B}
   =v\log\frac{\theta_D}{\theta_*}
          +(1-v)\log\frac{1-\theta_D}{1-\theta_*}.
\]
As a function of $\theta_D$ on $[0,1]$ the right side is
maximal at $\theta_D=v$, with the usual convention at an
endpoint. Applying $\log t\le t-1$ at the maximum and using
$B(v-\theta_*)=\theta_*N$, we find
\begin{equation}\label{eq:tiltpositive}
 \Delta_D\le\frac{B(v-\theta_*)^2}{\theta_*(1-\theta_*)}
      =\frac{\theta_*N^2}{(1-\theta_*)B}.
\end{equation}
For $n\le k/2$ this is $O(N^2/(kR))$. The second derivative of
$\log\E_*\exp(tN)$ is a sum of Bernoulli variances, at most
$k/4$. Since the value and first derivative vanish at zero,
optimising the exponential bound gives
$\PP_*(|N|>v)\le2\exp(-2v^2/k)$. Integration gives
$\E_*\exp(CN^2/(kR))\ll_C1$. For $n>k/2$ use
$\Delta_D\le-kf(s_*)+A_*s_*=O(k\log R/R)=o(k)$.
As $n_*=o(k)$, this part contributes $\ll\exp(-ck)$ to
$\E_*K_D^2$, proving the claim.

Set $\mathcal G_y=\mathcal C_y\cap\{|\sigma_D|\le R^{-3}\}$.
By \eqref{eq:fourth} and Cauchy--Schwarz,
\[
 \PP_*(\mathcal G_y^c)\ll z^{-1/2}+R^8/z^2,\qquad
 \E_*[K_D\ind_{\mathcal G_y^c}]\ll\PP_*(\mathcal G_y^c)^{1/2}.
\]
Both are $O_J(R^{-J})$ for every fixed $J$. This also proves
the assertion about $\mathcal C_y^c$.

\emph{The quadratic term.}
Put $U_D=A_*\sigma_D^2/(2(1-\theta_*))$. We use the identity
\[
 \Delta_D=(k-n_*)\{f(s_D)-f(s_*)-f'(s_*)\sigma_D\}
                  -N\{f(s_D)-f(s_*)\}.
\]
Here $f''(s_*)=-\theta_* /(1-\theta_*)^2$ and
$(k-n_*)f'(s_*)=A_*$. On $\mathcal G_y$ the first three
derivatives between $s_D$ and $s_*$ are $O(\theta_*)$. Thus
\[
 |\Delta_D+U_D|\ll A_*|\sigma_D|^3+\theta_*|N\sigma_D|.
\]
By \eqref{eq:fourth},
\[
 \|(\Delta_D+U_D)\ind_{\mathcal G_y}\|_{L^2(\PP_*)}
 \ll A_*R^{-3}(\E_*\sigma_D^4)^{1/2}
      +\theta_*(\E_*N^4\,\E_*\sigma_D^4)^{1/4}
 \ll R^{-3}.
\]
Since $U_D\ge0$, the mean value theorem gives
$|K_D-\ee^{-U_D}|\le(1+K_D)|\Delta_D+U_D|$.
Cauchy--Schwarz on $\mathcal G_y$ and the exceptional set
estimate on its complement yield
$\E_*|K_D-\ee^{-U_D}|\ll R^{-3}$. Finally
$0\le \ee^{-U_D}-1+U_D\le U_D^2/2$ and
$\E_* U_D^2\ll A_*^2\E_*\sigma_D^4\ll R^{-2}$. Hence
\begin{equation}\label{eq:weightLone}
 \E_*\left|\frac{W_D}{\mathcal Z\,\PP_*(D)}
       -1+\frac{A_*}{2(1-\theta_*)}\sigma_D^2\right|
                 \ll R^{-2}.
\end{equation}
This proves \eqref{eq:linweight} on multiplication by $H_D$.
For the correction term Cauchy--Schwarz gives
\[
 |\E_*(U_D H_D)|\le \|U_D\|_2\|H_D\|_2
       \ll R^{-1}(\E_*H_D^2)^{1/2}
       \le R^{-1}\sqrt{\E_*H_D}.\qedhere
\]
\end{proof}

\subsection{The probability of \texorpdfstring{$G>y$}{G greater than y}}
The two terms of relative order $1/R$ come from the quadratic
character of $2$ and the variance of $s_D$.

\begin{proposition}\label{prop:exactprime}
Assume \eqref{eq:D}. With the notation of Lemma~\ref{lem:prodmodel},
\begin{equation}\label{eq:multtail}
 \PP_\infty(G>y)=\frac{\mathcal Z}{2}
  \left(1-\frac{\ee^{-\gamma}+1/2}{R}+O\left(\frac{\log R}{R^2}\right)\right).
\end{equation}
The same formula holds for $\Px$ in the range \eqref{eq:shortx}.
\end{proposition}
\begin{proof}
Put $S'=\sum_D w_DB_D$. From \eqref{eq:linweight} with $H_D=1$
we obtain
\[
 \frac{S}{\mathcal Z}
 =1-\frac{A_*}{2(1-\theta_*)}\E_*\sigma_D^2+O(R^{-2})
 =1-\frac1{2R}+O(R^{-2}).
\]
On $\mathcal C_y$ we have $C_D\ll1$. On its complement use
$C_D\ll \log y$ and Lemma~\ref{lem:prodmodel}. Thus
$\sum_D C_DW_D\ll S+R^{-5}\mathcal Z\log y\ll S$, and the error in
\eqref{eq:abscost} is $O(S/R^2)$. By the estimates following
\eqref{eq:smallpert} the sifted contribution of $b=3,7$ is
$O(S\exp(-cz/R^2)+R^{-5}\mathcal Z\log y)$.

Now $w_DB_D\le W_D$ everywhere. By \eqref{eq:smallpert},
$S'=S(1+O((\log R)/R^2))$. On $\mathcal G_y$ we have
$\theta_D=\ee^{-\gamma}/R+O(R^{-3})$ by $|\theta_D-\theta_*|\le|\sigma_D|/2$.
The complement has $W_D$-mass $O(S/R^5)$. Thus
$\sum_D w_DB_D\theta_D=S'(\ee^{-\gamma}/R+O(R^{-3}))$. By
\eqref{eq:trueavoid} the joint probabilities of $G>y$ with
$b=1,5$ are respectively
\begin{equation}\label{eq:classmasses}
        \frac{S'}4+O(S/R^2),\qquad
        \frac{S'}4(1-2\ee^{-\gamma}/R)+O(S/R^2).
\end{equation}
Adding gives $(S/2)(1-\ee^{-\gamma}/R+O((\log R)/R^2))$. Substitution of
$S/\mathcal Z$ proves \eqref{eq:multtail} for $\PP_\infty$.

For the passage to $\Px$ take the quotient in
\eqref{eq:shortx} to be at most $1-\varepsilon$. Then
$y\ll\logx_2\logx_3^2$ by monotonicity of $y/\log^2 y$.
Proposition~\ref{prop:first} for the limiting law gives
\[
 -\log\PP_\infty(G>y)=(1+o(1))\ee^{-\gamma}y/(\log y)^2
       \le (1-\varepsilon/2)\logx_2.
\]
As $R\ll\logx_3$, the error $O(\logx_2/\logx)$ in
\eqref{eq:variation} is $o(\PP_\infty(G>y)/R^2)$.
\end{proof}

\emph{The third term revisited.}
For $q\le z$ retain only the second summand in each factor of
\eqref{eq:product}. The error in the logarithm is
$O(q\ee^{-A_*/q})=O(1)$ per prime. For $z<q\le2z$ each
logarithm is $O(1)$, and for $q>2z$ it is $O(\sqrt z/q)$.
Since $\sum_{3\le q\le z}\log(q-1)=z+O(z/R)$ and
$\sum_{3\le q\le z}\beta_q=s_*+O(R^{-2})$ by \eqref{eq:logistic},
the term $A_*s_*$ cancels to within $O(z/R)$. Hence
\[
 -\log\mathcal Z=\ee^{-\gamma}k/R+\ee^{-2\gamma}k/(2R^2)+z+O(z/R).
\]
Using $k=y/\log y+y/(\log y)^2+O(y/(\log y)^3)$ and
$R=\log y-3\log_2 y-\gamma+O(\log_2 y/\log y)$ from \eqref{eq:zyn}, we recover
$-\log\PP_\infty(G>y)=\ee^{-\gamma}H(\log y+3\log_2 y+2+\gamma+\ee^{-\gamma}/2)+O(\err)$.
The second term in the expansion of $k$ and the product of the
primes up to $z$ each contribute $\ee^{-\gamma}H$.

\subsection{The restriction \texorpdfstring{$G>y$}{G greater than y}}
\label{sec:conditional}
Dividing the two expressions in \eqref{eq:classmasses} by their
sum, with $O(S/R^2)$ allowed for $b=3,7$, gives the proportions
in Theorem~\ref{th:twolaws}. We cancel $S'$ before estimating
it, saving a factor $\log R$ in the error for the median.

Take $B=\{G>y\}$ or its intersection with $b=1$ or $b=5$.
If $\Delta<\PP_\infty(B)$ bounds the absolute errors for $B$
and $A\cap B$, then
\begin{equation}\label{eq:divide}
 \left|\Px(A\mid B)-\PP_\infty(A\mid B)\right|
                   \le\frac{2\Delta}{\PP_\infty(B)-\Delta}.
\end{equation}
For every event determined by $(g,G,b,D)$, even with moving
thresholds, \eqref{eq:augmented} gives $\Delta\ll\logx_2/\logx$
since $y\le\logx$ here. The three probabilities $\PP_\infty(B)$
are comparable by \eqref{eq:classmasses}. By the proof of
Proposition~\ref{prop:exactprime} the right side of \eqref{eq:divide}
is $\ll_\varepsilon\logx_2/\logx^{\varepsilon/2}=o(R^{-J})$
for every fixed $J$.

For $b=1,5$ write $\E_b^\circ$ for the mean over $D$ given
$b,\mathcal N$ under $\PP_\infty$. The weights are proportional
to $w_DB_D$ and $w_DB_D(1-2\theta_D)$, respectively. In either
class we may replace $g$ given $G>y$ by $\min\mathcal S$ given
$\mathcal N$, with $\min\varnothing=+\infty$. Up to $2z$ the
distribution functions differ by $O(R^{-2})$, even with further
restrictions on $D$ in the numerators. Indeed \eqref{eq:abscost}
gives $O(S/R^2)$ before division, and both denominators are
$\asymp S$ by \eqref{eq:classmasses}.

For the median we use the following estimate. Uniformly for
$0\le H_D\le1$ and $b=1,5$,
\begin{equation}\label{eq:raretransfer}
 \left|\E_b^\circ H_D-\E_*H_D\right|
       \ll \frac{(\E_*H_D^2)^{1/2}}{R}+\frac1{R^2}.
\end{equation}
By \eqref{eq:weightLone}, for $U_D=A_*\sigma_D^2/(2(1-\theta_*))$,
\[
 \mathcal Z^{-1}\sum_D W_DH_D
    =\E_* H_D-\E_*(U_D H_D)+O(R^{-2}),\qquad
 \|U_D\|_2\ll R^{-1}.
\]
The correction is $O(\|H_D\|_2/R)$, so the left side is
$O(\|H_D\|_2+R^{-2})$, with the norm taken under $\PP_*$.
By \eqref{eq:smallpert} each class weight is $W_D(1+O(1/R))$
on $\mathcal G_y$ and at most $W_D$ everywhere. Since
$\sum_{D\notin\mathcal G_y}W_D\ll\mathcal Z/R^5$, replacing
$W_D$ by the class weight costs $O(\|H_D\|_2/R+R^{-3})$.
The new sum with $H_D=1$ is $1+O(1/R)$. Dividing by it gives
\eqref{eq:raretransfer}, since $\E_*H_D\le\|H_D\|_2$.

Thus $\mathcal G_y^c$ has probability $O(R^{-5})$ in either
sifted class and $O(R^{-2})$ on restoring primitive roots,
as asserted after Theorem~\ref{th:twolaws}. In averages under
$\PP_*$ set probabilities conditional on $D,b,\mathcal N$
equal to zero when $\PP_\infty(\mathcal N\mid D,b)=0$. For
$b=1,5$ this occurs only off $\mathcal G_y$ by \eqref{eq:trueavoid}.

\subsection{The exponential law for \texorpdfstring{$p\equiv5\bmod8$}{p congruent to 5 modulo 8}}
Let $b=5$ and $h=tR$ with $t>0$ fixed. Take $D\in\mathcal G_y$.
Then all odd primes up to $h$ are quadratic residues and $2$ is a
nonresidue. The nonresidues up to $h$ are therefore the integers
with $v_2(n)$ odd. Their number is
\[
 \sum_{j\ge0}\left(\left\lfloor\frac h{2^{2j+1}}\right\rfloor
                  -\left\lfloor\frac h{2^{2j+2}}\right\rfloor\right)
                      =\frac h3+O(\log h).
\]
Their odd prime factors lie in $D$. Excluding the odd primes
outside $D$ thus leaves the $X_\ell(q)$ for these factors
unrestricted. Omitting $2\notin\mathcal S$ changes any probability
by at most $2\theta_D=O(1/R)$. We do this only for fixed $t$.

Set $P=(\log h)^4$ and retain only those nonresidues with
$v_q(n)=1$ for some $q>P$. This discards $o(h)$ integers. Indeed
$O(h/P)$ are divisible by some $q^2$ with $q>P$, and Rankin's
argument \cite{Rankin} bounds the number of $P$-smooth integers by
\[
 h^{7/8}\prod_{q\le P}(1-q^{-7/8})^{-1}
        \le h^{7/8}\exp(O(P^{1/8}))=o(h).
\]
An omitted nonresidue belongs to $\mathcal S$ with probability
zero if it is an $\ell$th power in $\Z$ for some $\ell\in D$,
and $2\theta_D$ otherwise. The probability that any omitted
integer belongs to $\mathcal S$ is therefore $o(h)\theta_D=o(1)$.

For each retained $n$ put $E_n=\{n\in\mathcal S\}$ and write
$m\sim n$ if $(m,n)$ has a prime factor exceeding $P$. Choose
$q>P$ with $v_q(n)=1$. With the residues at all other primes
fixed, the $X_\ell(n)$ are independent and uniform. Hence
$E_n$ has probability $2\theta_D$ independently of the entire
family of $E_m$ with $m\not\sim n$, since these involve no $q$.

For distinct retained $m,n$ the vectors of prime exponents
are primitive and distinct, hence not proportional. Thus some
primes $q_1,q_2$ satisfy
\[
 0<|v_{q_1}(m)v_{q_2}(n)-v_{q_2}(m)v_{q_1}(n)|\ll(\log h)^2 .
\]
For $\ell>C(\log h)^2$ this gives independence of $X_\ell(m)$
and $X_\ell(n)$. Omitting smaller $\ell$ and using Mertens'
formula gives $\PP(E_m\cap E_n)\ll\theta_D^2(\log\log h)^2$.
There are $\ll\sum_{q>P}(h/q)^2\ll h^2/P$ pairs with $m\sim n$.

Order the events arbitrarily. Let $F_i$ be the event that none
of the first $i$ occurs, and $F'_i$ the corresponding event for
the preceding non-neighbours of $i$. Since $E_i$ and $F'_i$ are
independent and
$F'_i\setminus F_{i-1}\subseteq\bigcup_{j<i,\,j\sim i} E_j$,
\[
 |\PP(F_i)-(1-\PP(E_i))\PP(F_{i-1})|
 \le\sum_{j<i,\,j\sim i}
      \big(\PP(E_i\cap E_j)+\PP(E_i)\PP(E_j)\big).
\]
Iterating costs $O(h^2\theta_D^2(1+\log\log h)^2/P)=o(1)$.
Thus the probability of no sifted integer up to $h$ is
$(1-2\theta_D)^{h/3+o(h)}+o(1)$ uniformly on $\mathcal G_y$.
There $R\theta_D=\ee^{-\gamma}+O(R^{-2})$. Averaging and using
Section~\ref{sec:conditional} gives \eqref{eq:smallg}, the case
$t=0$ being immediate.

For the median keep $2\notin\mathcal S$ and fix the $X_\ell(2)$
accordingly. On $\mathcal C_y$ every odd prime $q\le z/4$
lies in $D$ and is a square modulo $p$, so $\mathcal N$ imposes
no condition on the $X_\ell(q)$. Thus $2q\in\mathcal S$ holds
independently for these primes with probability $2\theta_D$.
The probability that $\min\mathcal S>z/2$ is therefore at most
$(1-2\theta_D)^{\pi(z/4)-1}\ll\exp(-cz/R^2)$, uniformly in the
fixed residues.

\subsection{The Gumbel law for \texorpdfstring{$p\equiv1\bmod8$}{p congruent to 1 modulo 8}}
Let $b=1$ and put
\begin{equation}\label{eq:edge}
 A=zR,\qquad v=2R-3\log R-\log 8-\gamma+t,\qquad r=A/v .
\end{equation}
We have $2r\sim z$ uniformly for $-C\le t\le\log R+C$, with $C>0$ fixed.
On $\mathcal C_y$ all primes up to $2z/5$ are quadratic residues. A composite
$n\le2r$ in $\mathcal S$ therefore has a prime factor $q>2z/5$ outside
$D$. Since $3q>2r$, we have $n=2q$ with
$q\in J_D=\{q\in\mathcal P\setminus D:2z/5<q\le r\}$.
Under $\PP_*$, $M=|J_D|$ is a sum of independent indicators with mean
\begin{equation}\label{eq:holes}
 \mu=\E_*M=\frac{A^2\ee^{-v}}{v^3\log(A/v)}
       \big(1+O_C(R^{-1})\big)
     =R\ee^{\gamma-t}\big(1+O_C((\log R)/R)\big).
\end{equation}
Indeed $q\asymp z$ and $A_*=A+O(z/R)$ give
\[
 \frac{1-\rho_q}{\rho_q}=(q-2)(1-\theta_*)\ee^{-A_*\beta_q}
   =q\ee^{-A/q}(1+O(R^{-1}))\ll_C R^3/z.
\]
Hence we may sum $q\ee^{-A/q}$ with relative error $O_C(1/R)$.
By monotonicity and the prime number theorem with remainder,
\[
 \sum_{2z/5<q\le r}q\ee^{-A/q}
   =A^2\int_v^{5R/2}\frac{\ee^{-s}}{s^3\log(A/s)}\dd s
        +O\big(zr\ee^{-v-c\sqrt R}\big),
\]
on putting $s=A/u$ in the integral over $u$. Relative to the
first main term in \eqref{eq:holes} this error is
$O(R^2\ee^{-c\sqrt R})$. On $v\le s\le5R/2$ the logarithmic
derivative of $s^{-3}/\log(A/s)$ is $O(1/R)$.
Writing $s=v+h$, its ratio to the value at $v$ is
$1+O(h/R)$, since $0\le h\ll R$. Integration against
$\ee^{-h}$ proves \eqref{eq:holes} as $5R/2-v\gg R$.

Conditional on $D$ and the values $X_\ell(2)$, put
\[
 Q_D=\prod_{\substack{\ell\in D\\X_\ell(2)\ne0}}
                          \left(1-\frac1{\ell-1}\right),\qquad
       d_q=\frac{q-1}{q-2}.
\]
For $q\in J_D$ the conditional probability that $2q\in\mathcal S$
given $q\notin\mathcal S$ is
\begin{equation}\label{eq:double}
                p_q=\frac{d_q\theta_D}{1-d_q\theta_D}(1-Q_D).
\end{equation}
Indeed $(2q/p)=(q/p)$ since $2$ is a square. Given
$X_\ell(2q)\ne0$, the residue $X_\ell(q)$ is uniform outside
$-X_\ell(2)$. Its probability of vanishing is $1/(\ell-1)$
if $X_\ell(2)\ne0$ and zero otherwise. Hence $Q_D$ is the
probability that $q\in\mathcal S$ given $2q\in\mathcal S$.
Before excluding $q$, each of $q,2q$ belongs to $\mathcal S$
with probability $d_q\theta_D$. This proves \eqref{eq:double}.
Fix the common residues $X_\ell(2)$. Excluding each odd prime
now involves only its own symbol and residues. Hence the
conditions $2q\in\mathcal S$ are independent given $\mathcal N$,
$D$ and the $X_\ell(2)$. Since $2$ is a square, $\mathcal N$
leaves the latter unrestricted. In particular
\[
 \E(Q_D\mid D)
 =\prod_{\ell\in D}\left(\frac1\ell+
    \left(1-\frac1\ell\right)\left(1-\frac1{\ell-1}\right)\right)
 =\prod_{\ell\in D}(1-1/\ell)=2\theta_D .
\]

\emph{A uniform estimate.}
For $D\in\mathcal G_y$ set
\[
 H_D=\PP(\min\mathcal S\le2r\mid D,\ b=1,\ \mathcal N)
    =\E\left(1-\prod_{q\in J_D}(1-p_q)\ \middle|\ D\right),
\]
where we average over the $X_\ell(2)$. Put $H_D=0$
off $\mathcal G_y$. Since $d_q=1+O(1/z)$ and
$\theta_D=\ee^{-\gamma}/R+O(R^{-3})$ on $\mathcal G_y$, \eqref{eq:double}
gives
\[
 p_q\ll R^{-1},\qquad
 \E\big(|p_q-\ee^{-\gamma}/R|\mid D\big)\ll R^{-2}+R^{-1}\E(Q_D\mid D)
                                  \ll R^{-2}.
\]
Replace the factors $1-p_q$ by $1-\ee^{-\gamma}/R$ one at a time, then
average over the $X_\ell(2)$. Since all factors lie in $[0,1]$,
on $\mathcal G_y$ we obtain
\[
 H_D\ll M/R,\qquad
 \left|H_D-\{1-(1-\ee^{-\gamma}/R)^M\}\right|\ll M/R^2 .
\]
Apply \eqref{eq:raretransfer} to the lower tail $H_D$ before
taking complements. Since $\E_*M^2\le\mu+\mu^2$, we have
$\|H_D\|_2\ll(\sqrt\mu+\mu)/R$. Thus uniformly for
$-C\le t\le\log R+C$,
\[
 \begin{aligned}
 \PP_\infty(g>2r\mid G>y,\ b=1)
   &=\E_*(1-\ee^{-\gamma}/R)^M+O_C((1+\mu)/R^2)\\
   &=\exp(-\ee^{-\gamma}\mu/R)+O_C((1+\mu)/R^2).
 \end{aligned}
\]
Here we have included $O(R^{-2})$ from \eqref{eq:abscost}
after division and $O(R^{-5})$ from $\mathcal G_y^c$ in the two
sifted measures. For the last equality,
\[
 \log\E_*(1-\ee^{-\gamma}/R)^M
  =\sum_{2z/5<q\le r}\log(1-\ee^{-\gamma}(1-\rho_q)/R)
  =-\ee^{-\gamma}\mu/R+O(\mu/R^2).
\]
At fixed $t$, $\ee^{-\gamma}\mu/R\to\ee^{-t}$ and the event in
\eqref{eq:bigg} is $g>2r$. This proves \eqref{eq:bigg}
by \eqref{eq:divide}.

\subsection{The median}
The class $b=1$ must supply a lower tail of order $1/R$.
Put $t=\log R+\gamma+w$, $|w|\le1$. Then $v=2R-2\log R-\log8+w$.
Retaining $v^{-3}$ in \eqref{eq:holes}, we use
\[
 A^2\ee^{-v}=8R^4\ee^{-w},\qquad
 \left(\frac{2R}{v}\right)^3
     =1+\frac{3\log R}{R}+O(R^{-1}),\qquad
 \log(A/v)=R+O(1).
\]
Thus $\mu=\ee^{-w}(1+3(\log R)/R+O(R^{-1}))$ uniformly for
$|w|\le1$. Since $\|H_D\|_2\ll\sqrt{\mu+\mu^2}/R\ll1/R$,
\eqref{eq:raretransfer} costs $O(R^{-2})$, as does replacing
the $M$ factors. Expanding $1-\exp(-\ee^{-\gamma}\mu/R)$ gives
\[
 \PP_\infty(g\le2r\mid G>y,\ b=1)
    =\frac{\ee^{-\gamma-w}}{R}\left(1+\frac{3\log R}{R}\right)+O(R^{-2}).
\]
For $b=5$ the bound at $z/2<2r$, together with
\eqref{eq:abscost}, gives a conditional upper tail $O(R^{-2})$.
The classes $b=3,7$ have total conditional mass $O(R^{-2})$.
Since $S'\sim S$, we obtain from \eqref{eq:classmasses}
\[
 \PP_\infty(b=1\mid G>y)
   =\frac{S'/4+O(S/R^2)}{(S'/4)(2-2\ee^{-\gamma}/R)+O(S/R^2)}
   =\frac1{2-2\ee^{-\gamma}/R}+O(R^{-2}).
\]
Thus, with $m(w)=2zR/(2R-2\log R-\log8+w)$,
\begin{equation}\label{eq:medianedge}
 \PP_\infty(g>m(w)\mid G>y)
   =\frac12+\frac{\ee^{-\gamma}}{2R}\left\{1-\ee^{-w}
             \left(1+\frac{3\log R}{R}\right)\right\}+O(R^{-2}).
\end{equation}
This holds also for $\Px$ by \eqref{eq:divide}. At
$w_\pm=(3\log R\pm B)/R$ the braces equal $\pm B/R+O_B((\log R)^2/R^2)$.
Choose $B$ so that $\ee^{-\gamma}B/2$ exceeds twice the implied constant in
\eqref{eq:medianedge} for both laws on $[-1,1]$. For large $R$ the
probabilities at $w_+,w_-$ lie respectively above and below $1/2$.
Since $m(w)$ decreases, $m(w_+)<m_y\le m(w_-)$ for every median. Taking reciprocals
gives \eqref{eq:median} and completes the proof of Theorem~\ref{th:twolaws}. \qed

\subsection{The least odd prime not dividing \texorpdfstring{$p-1$}{p minus one}}
By Martin and Pollack \cite[Theorem~1.1]{MP}, the mean of
$\min\{n\ge1:\chi(n)\notin\{0,1\}\}$ over nonprincipal characters
$\chi$ modulo $p-1$ is $P_-(p)+o(1)$ as $p\to\infty$.

\begin{corollary}\label{cor:gap}
Under the hypotheses of Theorem~\ref{th:twolaws} put
\[
 U_y=\frac{zR}{P_-(p)}-2R+2\log R+\log8,\qquad
 V_y=\begin{cases}
       2zR/g-2R+3\log R+\log 8+\gamma,& b=1,\\
       g/R,& b=5 .
     \end{cases}
\]
For $b=1,5$ separately, given $G>y$ and $p\equiv b\bmod8$,
$(U_y,V_y)$ converges in distribution to a pair of independent
variables. The first has the standard Gumbel law. The second
has the same law for $b=1$ and the exponential law of rate $2\ee^{-\gamma}/3$
for $b=5$. Thus $U_y$ has the standard Gumbel limit given $G>y$
alone.
\end{corollary}
\begin{proof}
Fix $w\in\R$. With $t=\log R+\gamma+w$ in \eqref{eq:edge},
the event $U_y<w$ is $P_->r$. For large $y$ it depends only
on $D$. On $\mathcal C_y$ it is equivalent to $M=0$.
Under $\PP_*$ the mean of $M$ tends to $\ee^{-w}$ by
\eqref{eq:holes}, and the largest individual probability is
$O(r\exp(-A/r))=o(1)$. Independence and
$\PP_*(\mathcal C_y^c)=o(1)$ give the limit $\exp(-\ee^{-w})$.

For $b=1$ now take a fixed $t$ in \eqref{eq:edge} and use $M$
for the count in this new interval. Since
$\operatorname{Var}_*M\le\mu$, we have $M/R\to\ee^{\gamma-t}$ in
mean square. On $\mathcal G_y$ the probability of
$\min\mathcal S>2r$ given $D,b=1,\mathcal N$ is $1-H_D$.
Its mean absolute difference from $(1-\ee^{-\gamma}/R)^M$, including
$\mathcal G_y^c$, is $O(\mu/R^2+R^{-5})$. Thus it tends in
mean to $\exp(-\ee^{-t})$. For $b=5$ and fixed $t\ge0$ the
convergence for $\min\mathcal S>tR$ is uniform on $\mathcal G_y$.

Multiplication by $\ind_{U_y<w}$ cannot increase the mean
absolute error. This gives the product of the limits, since
Section~\ref{sec:conditional} applies also to the joint events.
The two classes together have conditional probability $1+o(1)$.
\end{proof}

\section{Odd primitive roots and other restrictions}\label{sec:odd}
We omit $p=2$ but retain the denominator $\pi(x)$.

\subsection{Excluding a finite set of prime factors}

For fixed $f\ge2$ write $g^{(f)},G^{(f)}$ for the minima modulo
$p$ restricted to integers coprime to $f$. Thus $g^{(2)}=g(2p)$
and $G^{(2)}=G(2p)$. Existence follows by Dirichlet's theorem
applied to a primitive class modulo $p$ and the class $1$
modulo the largest divisor of $f$ prime to $p$. For
$0\le\eta\le\xi\le1$ put
\[
 \cA^{(f)}_{\xi,\eta}
   =\{G^{(f)}>y,\ g^{(f)}>\xi y,\ g(p)>\eta y\}.
\]
For primes $q$ put
\begin{equation}\label{eq:insertlist}
 v(q)=\begin{cases}
       \xi/q,&q\nmid f,\\
       \eta/q,&q\mid f .
      \end{cases}
\end{equation}
Arrange the positive $v(q)$ in nonincreasing order, retaining
multiplicities and appending zeros if necessary. Write $v_j$
for the $j$th entry and $\cH_f(\xi,\eta)$ for the sum in
\eqref{eq:entropy} with $C_0=0$ and $C_j=\ee^{-\gamma}(1-v_j)$ for $j\ge1$.

\begin{theorem}\label{th:restrict}
Assume \eqref{eq:D} and \eqref{eq:range}. Uniformly for
$0\le\eta\le\xi\le1$,
\begin{equation}\label{eq:resttail}
 -\log\Px(\cA^{(f)}_{\xi,\eta})
 =\ee^{-\gamma}H\big(\log y+3\log_2 y+2+\gamma+\ee^{-\gamma}/2+\cH_f(\xi,\eta)\big)+O_f(\err).
\end{equation}
The estimate \eqref{eq:variation} holds for $(g^{(f)},G^{(f)})$
with its own limiting law and an implied constant depending on $f,b$.
It also holds for the joint law of $(g,G,g^{(f)},G^{(f)})$,
with weight $(G^{(f)})^b$.
\end{theorem}
\begin{proof}
Once $Z>f$ and $p>U$, all indexing primes are coprime to $f$,
so $c=c_1=\ee^{-\gamma}$. In place of \eqref{eq:cof} use
\[
  \{1\}\cup\{b\ge2: (b,f)=1,\ tb\le\xi\}
       \cup\{b\ge2: (b,f)>1,\ tb\le\eta\}.
\]
Since $\eta\le\xi$, each cofactor occurs with all its prime
factors. Thus $V$ contains all the valuation vectors precisely
when it contains $e_q$ for every $v(q)\ge t$. A space of
dimension $j-1$ contains at most $j-1$ such vectors. The first
$j-1$ give the longest possible interval $(v_j,1]$, even at
a tie, proving the formula for $C_j$.

For fixed $V$ the count in \eqref{eq:pnt} is still over a single
interval. The lists are nested and contained in the corresponding
lists for $\xi=1$ in \eqref{eq:cof}. Thus \eqref{eq:rowcounts},
Lemma~\ref{lem:rank} and \eqref{eq:patternsize} apply unchanged.
In Lemma~\ref{lem:prices} replace $\xi/p_j$ by $v_j$ and keep
$v_j\ge\delta$. The first $\ell$th power nonresidue in this
order has weight $\ell^{-j}$ at position $j$, irrespective of
ties. The geometric sum covers also the empty list. The
argument with $\mathcal W$ again uses only nesting.
Since $v_j\le1/p_j$, the error in \eqref{eq:entropyid} is uniform.
For the lower bound, $F_0$ still treats every integer supported
on $S$, and each remaining cofactor is at most $1/t_i$.
This proves \eqref{eq:resttail}.

Both lists in Section~\ref{sec:limits} use the same divisibilities.
For fixed $f$, deleting at most $\omega(f)$ primes from each
$A_j$ in Lemma~\ref{lem:crude} leaves its bound unchanged.
When $G^{(f)}\le B$ the conditions up to $B$ determine all four
minima. Otherwise use $\max(g,G,g^{(f)},G^{(f)})=G^{(f)}$ and
\eqref{eq:resttail} with $\xi=\eta=0$. This proves the weighted
estimates.
\end{proof}

\begin{corollary}\label{cor:odd}
Assume \eqref{eq:D}. Then
\begin{equation}\label{eq:oddmeans}
 \frac1{\pi(x)}\sum_{2<p\le x}(g(2p),G(2p))
 =(\mu_{\rm o},M_{\rm o})+
 O\left(\frac{\logx_2^2\logx_3^2}{\logx}\right),
\end{equation}
where $\mu_{\rm o}<M_{\rm o}$ are the two series in \eqref{eq:EM}
with the lists in \eqref{eq:density} restricted to odd integers.
In the range \eqref{eq:range},
\begin{align}
 -\log\Px(g>y\mid g(2p)>y)
   &=\tfrac{2\ee^{-\gamma}}{3}h_2(1/4)H+O(\err),\label{eq:paritygap}\\
 -\log\Px(g(2p)>y\mid G(2p)>y)
   &=\big(\kappa-\tfrac{2\ee^{-\gamma}}{3}h_2(1/4)\big)H+O(\err).
 \label{eq:oddgap}
\end{align}
\end{corollary}
\begin{proof}
Take $f=2$, $b=1$ for the means. The conditions
$\cA^{(2)}_{1,1}$, $\cA^{(2)}_{1,0}$ and $\cA^{(2)}_{0,0}$ are
$g(p)>y$, $g(2p)>y$ and $G(2p)>y$, respectively.
For $(1,1)$ the first two normalised slopes are $1/2,1/6$.
Indeed, from abscissa one the chords to two and three have
slopes $1/6,3/20$, and every longer chord has slope less than
$1/6$. Passing to $(1,0)$ combines these first two slopes into
$2/3$ and leaves the rest unchanged. Thus
$\cH_2(1,1)-\cH_2(1,0)=(2/3)h_2(1/4)$, while $\cH_2(0,0)=0$.
Subtracting \eqref{eq:resttail} in pairs and using \eqref{eq:kapseries}
gives \eqref{eq:paritygap} and \eqref{eq:oddgap}. Since at least
two slopes remain positive, $\cH_2(1,0)>0$. The limiting
proportions for $g(2p)>y$ and $G(2p)>y$ therefore differ for
all large $y$, as in Section~\ref{sec:limits}. Summation gives
$\mu_{\rm o}<M_{\rm o}$.
\end{proof}

\subsection{The effect of restoring small multiples}
Put $\mathcal D_f(\eta)=\ee^{-\gamma}(\cH_f(1,\eta)-\cH_f(1,0))$.
By \eqref{eq:resttail}, uniformly for $0\le\eta\le1$,
\begin{equation}\label{eq:condinsert}
 -\log\Px(g>\eta y\mid g^{(f)}>y)
                    = H\mathcal D_f(\eta)+O_f(\err).
\end{equation}

\begin{proposition}\label{prop:insert}
For fixed $f\ge2$, $\mathcal D_f(\eta)>0$ for $0<\eta\le1$ and
\begin{equation}\label{eq:insert}
 \mathcal D_f(\eta)\sim \ee^{-\gamma}\eta^2\log(1/\eta)
                            \sum_{q\mid f,\ q\ {\rm prime}}q^{-2}
                        \qquad(\eta\to0^+).
\end{equation}
Consequently, under \eqref{eq:D} and \eqref{eq:range}, if
$\eta\to0$ and $\eta/\sqrt{\log_2 y/\log y}\to\infty$, then
\[
 -\log\Px(g>\eta y\mid g(2p)>y)
                  \sim \tfrac{\ee^{-\gamma}}{4}H\eta^2\log(1/\eta).
\]
\end{proposition}
\begin{proof}
Insert the entries $\lambda=\eta/q$ for primes $q\mid f$, one
at a time, into the list of reciprocals of the primes not dividing
$f$. Just before one such insertion let the list be $v_1,v_2,\ldots$
and put $v_0=1$. Insert $\lambda$ at position $m$, after any ties.
Write $\Psi_-,\Psi_+$ for \eqref{eq:psi} before and after
insertion. By the comparison following Lemma~\ref{lem:entropy},
the increase in $\ee^{-\gamma}\cH$ is
\begin{equation}\label{eq:insertint}
                 \int_0^{\ee^{-\gamma}}(\Psi_-(s)-\Psi_+(s))\dd s .
\end{equation}
Since $\Psi_-(s)=\ee^{-\gamma}/s-\min_{j\ge0}(j+\ee^{-\gamma}v_j/s)$, the integrand
lies between zero and one. Indeed, no entry decreases at a fixed
position and each old entry moves at most one place. For fixed
$\lambda>0$ and small $s$ both minima occur beyond $m$, since
some later entry is strictly smaller. The integrand then equals
one, proving positivity.

As $\lambda\to0$ the prime number theorem gives
\[
 m\sim(\lambda\log(1/\lambda))^{-1},\qquad
 v_{\lfloor tm\rfloor}/\lambda\longrightarrow 1/t
\]
uniformly on compact subintervals of $0<t<\infty$. A bounded
number of previous insertions does not affect either assertion.
Set $s=u\ee^{-\gamma}\lambda/m$ for fixed $u>0$. Dividing the expression
to be minimised by $m$, we obtain, for $j/m\to t>0$,
\[
                   \frac jm+\frac{v_j}{u\lambda}
                        \longrightarrow t+\frac1{ut}.
\]
The same limit holds after insertion. Comparison with $j=m$
gives $j/m\ll_u1$ at either minimum. For $j\le\delta m$ the
second term is at least $v_{\lfloor\delta m\rfloor}/(u\lambda)$,
which tends to $1/(u\delta)$. Taking $\delta$ small gives
$j/m\gg_u1$. Hence $j/m$ tends to the unique minimiser $u^{-1/2}$.

For $u<1$ both minima eventually occur to the right of $m$,
and the integrand in \eqref{eq:insertint} is one. For $u>1$
both occur to the left and it is zero. In each list the least
minimising index is nonincreasing in $s$, as one sees by
comparing the minima of $sj+\ee^{-\gamma}v_j$ at two values of $s$.
Thus the conclusion for $u=2$ holds for all $u\ge2$ at once.
Changing variables to $u$ and applying bounded convergence
on $[0,2]$, we find that \eqref{eq:insertint} is asymptotic to
$\ee^{-\gamma}\lambda/m\sim \ee^{-\gamma}\lambda^2\log(1/\lambda)$. Summation over the
prime divisors of $f$ gives \eqref{eq:insert}.

At $\eta=A\sqrt{\log_2 y/\log y}$ we have
$\eta^2\log(1/\eta)\sim A^2(\log_2 y)^2/(2\log y)$ for every fixed $A>0$.
By monotonicity near zero the error in \eqref{eq:condinsert}
is therefore negligible under the stated condition. Take $f=2$.
\end{proof}

\appendix
\section{Numerical evaluation of the constant}\label{app:number}

Write $b_j$ for the slopes obtained from $0,1-1/p_1,\ldots,1-1/p_N$
and $\widetilde b_j$ for those obtained on appending $1$. Then
\begin{equation}\label{eq:bracket}
 -\sum_{j\le N+1}\widetilde b_j\log\widetilde b_j
 \le\QR\le
 -\sum_{j\le N}b_j\log b_j+
       \frac{2\log p_N+3}{p_N}+\frac{1-N}{p_N^2}.
\end{equation}
Put $\Psi_0(s)=\max\{0,\sup_{j\ge1}((1-1/p_j)/s-j)\}$.
For $j>N$ each term is at most $1/s-(N+1)$. Thus appending
$(N+1,1)$ gives an upper bound for $\Psi_0$ and hence, by
\eqref{eq:entropyid}, the lower bound in \eqref{eq:bracket}.

Conversely truncate at $j=N$. The first $N$ differences,
and hence their averages $b_j$, are at least $s_0=p_N^{-2}$.
By \eqref{eq:entropyid},
\[
 \int_{s_0}^1\Psi_0(s)\dd s
       \ge\sum_{j\le N}\{b_j\log(b_j/s_0)-b_j+s_0\}.
\]
For $0<s<s_0$, taking $j=\lceil s^{-1/2}\rceil$ and using
$p_j\ge j$ gives $0\le 1/s-\Psi_0(s)\le 2/\sqrt s+1$.
Hence
\[
 \QR=-1-\log s_0-\int_{s_0}^1\Psi_0(s)\dd s
                 +\int_0^{s_0}(1/s-\Psi_0(s))\dd s .
\]
Substitution of the last two estimates, with
$\sum_{j\le N}b_j=1-1/p_N$, gives the upper bound.

Taking $N=10^6$, $p_N=15485863$ in \eqref{eq:bracket} gives
\begin{equation}\label{eq:certificate}
                0.97069272<\kappa<0.97069301 .
\end{equation}
Starting with successive differences, merge adjacent intervals
whenever their slopes increase. Each merger raises the polygon
at the common endpoint. The final polygon is the least concave
majorant since its vertices are original points.

All slopes are rational. Write $x=2^e u$, $1\le u<2$, and
use for $u$ and $2$
\[
 0\le\log u-2\sum_{i=0}^{29}\frac{t^{2i+1}}{2i+1}
   \le \frac{2t^{61}}{61(1-t^2)}<10^{-24},
 \qquad t=\frac{u-1}{u+1}\in[0,1/3].
\]
Rounding each summand down to a multiple of $10^{-24}$ gives
an interval of length $31\cdot10^{-24}$ for each reduced logarithm.
For Euler's constant we use
\[
 \frac1{2(N+1)}<\sum_{j=1}^N\frac1j-\log N-\gamma<\frac1{2N}.
\]
Indeed the middle expression is the sum over $j\ge N$ of
$\int_j^{j+1}(j+1-t)/(t(j+1))\dd t$. Bound each integral
between $1/(2(j+1)^2)$ and $1/(2j(j+1))$ and sum.
Rounding the reciprocals down costs at most $N\cdot10^{-24}$.
At the upper and lower endpoints for $\gamma$ use the Taylor
polynomials of degrees $23$ and $22$, respectively, for
$\ee^{-\gamma}$. Outward rounding gives
$970692722087\le10^{12}\kappa\le970693002295$, proving
\eqref{eq:certificate}. The \TeX\ source includes the calculation
and the finite checks.

\subsection*{Declarations}
OpenAI Codex (GPT-6) helped formulate
the results and proposed, drafted and checked proofs throughout. It searched the literature, prepared
references, drafted and revised the paper and conducted a
pre-submission review. It also wrote and ran the two Python
programs included, with instructions, in the \TeX\ source. The first uses rational arithmetic to establish
the numerical bounds \eqref{eq:certificate}. The second checks
finite examples. 

\subsection*{Acknowledgements}
This work is supported by the National Natural Science Foundation of China
(Grant Nos.\ 12571002, 12501007 and 12526407), Young Elite Scientists
Sponsorship Program by Henan Association for Science and Technology
(Grant No.\ 2026HYTP001), High-level Talent Research Start-up Project
Funding of Henan Academy of Sciences (Grant Nos.\ 241819033, 252019083 and
242019104) and High-level Achievement Award and Cultivation Project Funding
of Henan Academy of Sciences (Grant Nos.\ 20262319007, 20262319001 and
20262319003).

\end{document}